\documentclass[a4paper,11pt]{article}
\usepackage[latin1]{inputenc}
\usepackage[english]{babel}
\usepackage{amsmath}
\usepackage{amsfonts}
\usepackage{amssymb}
\usepackage{epsfig}
\usepackage{amsopn}
\usepackage{amsthm}
\usepackage{color}
\usepackage{graphicx}
\usepackage{subfigure}
\usepackage{enumerate}
\newtheorem{theorem}{Theorem}[section]

\newtheorem{lemma}[theorem]{Lemma}

\newtheorem*{theorem*}{Theorem}
\newtheorem*{lemma*}{Lemma}
\newtheorem*{remark*}{Remark}
\newtheorem*{definition*}{Definition}
\newtheorem*{proposition*}{Proposition}
\newtheorem*{corollary*}{Corollary}
\numberwithin{equation}{section}
\newcommand{\real}{\mathbb{R}}

\def\qed{\,\unskip\kern 6pt \penalty 500
	\raise -2pt\hbox{\vrule \vbox to8pt{\hrule width 6pt
			\vfill\hrule}\vrule}\par}
\definecolor{darkblue}{rgb}{0.05, .05, .65}
\definecolor{darkgreen}{rgb}{0.1, .65, .1}
\definecolor{darkred}{rgb}{0.8,0,0}
\newcommand{\beqn}{\begin{equation}}
	\newcommand{\eeqn}{\end{equation}}
\newcommand{\bear}{\begin{eqnarray}}
	\newcommand{\eear}{\end{eqnarray}}
\newcommand{\bean}{\begin{eqnarray*}}
	\newcommand{\eean}{\end{eqnarray*}}
\begin{document}
	
	\title{\huge \bf Traveling waves, interface behavior and optimal velocities for a generalized Burgers-Fisher-KPP equation with fast convection}
	
	\author{
		\Large Razvan Gabriel Iagar\,\footnote{Departamento de Matem\'{a}tica
			Aplicada, Ciencia e Ingenieria de los Materiales y Tecnologia
			Electr\'onica, Universidad Rey Juan Carlos, M\'{o}stoles,
			28933, Madrid, Spain, \textit{e-mail:} razvan.iagar@urjc.es},\\
		[4pt] \Large Ariel S\'{a}nchez,\footnote{Departamento de Matem\'{a}tica
			Aplicada, Ciencia e Ingenieria de los Materiales y Tecnologia
			Electr\'onica, Universidad Rey Juan Carlos, M\'{o}stoles,
			28933, Madrid, Spain, \textit{e-mail:} ariel.sanchez@urjc.es}\\
		[4pt] }
	\date{}
	\maketitle
	
	\begin{abstract}
		We classify the traveling wave solutions, in the form $u(x,t)=f(x+ct)$, to the generalized Burgers-Fisher-KPP equation
		$$
		\partial_tu=u_{xx}+k(u^n)_x+u^p-u^q, \quad (x,t)\in\real\times(0,\infty),
		$$
		with $n\in(0,2)$, $p>q>0$, $p>1$ and $k>0$. With respect to the range $n>1$, two striking differences are discovered in the so-called \emph{fast convection} range $n\in(0,1)$. First, interfaces appear when letting either $n\in(0,1)$ or $q\in(0,1)$, and we classify in detail the interface and tail behaviors of the wave profiles depending on the relative positions of the exponents $n$, $q$ and $(q+1)/2$. Second, the \emph{maximal velocity} of the non-decreasing wave profiles and the \emph{minimal velocity} of the non-increasing wave profiles are interchanged between these ranges. This is the effect of a \emph{duality transformation}, which is established and employed in the paper. We also study the asymptotic dependence with respect to $k$ of these optimal velocities.
	\end{abstract}
	
	\
	
	
	\smallskip
	
	
	\section{Introduction}
	
The goal of this paper is to derive a classification of the traveling wave solutions and a study of their supports, interfaces and optimal velocities to the following generalized Burgers-Fisher-KPP equation 
	\begin{equation}\label{eq1}
		\partial_tu=u_{xx}+k(u^n)_x+u^p-u^q, \quad (x,t)\in\real\times(0,\infty),
	\end{equation}
in the range of exponents
	\begin{equation}\label{range.exp}
		n\in(0,2)\setminus\{1\}, \quad q>0, \quad p>\max\{1,q\}, \quad k>0.
	\end{equation}
The range $n\in(0,1)$ for the convection exponent is referred in literature as the \emph{fast convection range}. We do not consider the case $n=1$, featuring a linear convection term, since a simple change of variable (translation) given in \cite{IS26a} reduces it to the non-convective equation. Moreover, we stress that the range $k<0$ is also included in our study, as it can be readily obtained by a change $x\mapsto-x$ in Eq. \eqref{eq1}. 

Convection-diffusion equations involving fast convection terms and possibly degenerate diffusion (but without reaction terms) have been analyzed in, for example, \cite{AD91, ADK88, DK88, PhL98}. As we shall see in our case, for $n\in(0,1)$ the convection will have a strong influence on the properties of the solutions, either dictating the movement of the wavefront (in opposition to the reaction terms) or generating interfaces, in strong contrast to the positivity guaranteed for $n\geq1$ and $q\geq1$. This strong influence on the dynamical properties of the solutions justify thus the given name of fast convection. Together with it, we also study the range $n\in(1,2)$, presenting technical differences with respect to the more standard convection range $n\geq2$ thoroughly analyzed (as well as the limiting case $n=1$) by the authors in \cite{IS26a, IS26b}. With respect to the reaction and absorption exponents, we stress here that we consider in our analysis both $q\geq1$ and $q\in(0,1)$, the latter interval being known in literature as the \emph{strong absorption range} and usually leading to compactly supported solutions and finite time extinction, as shown, for example, in \cite{HV92, HBS14}.

Two seminal papers published in the same year, \cite{Fi37, KPP37}, introduced what is known today as the (standard) Fisher-KPP equation
\begin{equation}\label{FKPP}
u_t=u_{xx}+u^p-u^q, \quad 1\leq p<q<\infty,
\end{equation}
derived from models in population dynamics. To be precise, let us mention that the case $p=1$, $q=2$ is analyzed in \cite{Fi37}, while \cite{KPP37} employs a general reaction term $f(u)$ whose main particular case is $f(u)=u-u^q$, $q>1$. In both papers, the importance for the large time behavior of some special solutions, known as \emph{traveling waves}, has been emphasized; more precisely, in \cite{KPP37} is shown that the solution taking as initial condition the Heaviside function 
\begin{equation}\label{Heav}
H_0(x):=\left\{\begin{array}{ll}0, & {\rm if} \ x<0,\\ 1, & {\rm if} \ x\geq0,\end{array}\right.
\end{equation}
converges as $t\to\infty$ towards the traveling wave with the minimal velocity $c=2$. Throughout the paper, by traveling wave solutions we understand solutions (to Eq. \eqref{eq1} in our case) having the form
\begin{equation*}
	u(x,t)=f(\xi)\geq0, \quad \xi=x+ct\in\real, \quad c\in\real,
\end{equation*}
the parameter $c$ being called \emph{the velocity} of the traveling wave.

Motivated by these results, equations of Fisher-KPP type became a very interesting and active research field in mathematics and it has been noticed, in many more general models and equations than \eqref{FKPP}, that the traveling waves are fundamental in describing the evolution of their general solutions, see for example the monographs and papers \cite{AW75, Sat76, Biro02, GK, SGM94, Ma10, DK12, DGQ20, DQZ20, G20, AH26} and references therein. In particular, in these works is established that general solutions (under suitable conditions on their initial data) approach as $t\to\infty$ geometric patterns in form of advancing fronts similar to some specific traveling waves (usually with the minimal velocity admitted by the equation). 

More recently, Burgers-Fisher-KPP equations, featuring a convection term together with the specific Fisher-KPP reaction term, have been analyzed in a number of works. An analysis of the admissible velocities for the existence of monotone traveling wave solutions whose profiles satisfy $0\leq f(\xi)\leq1$, $\xi\in\real$, has been done in \cite{MM02, MM03, MaOu21}, giving estimates on their values (that are no longer explicit, as in the classical paper \cite{KPP37}). A very detailed analysis and classification of traveling wave profiles for the Burgers-Fisher-KPP equation with either fast diffusion or fast convection, depending on the connection between these exponents, is given in \cite{Wang}. The large time behavior of general solutions to the Burgers-Fisher-KPP equation, showing the sharp convergence towards precise traveling waves, is established in \cite{AHR25, Xu24}. Let us stress here that, in the paper \cite{AHR25}, with the classical exponents $p=1$, $q=2$, an interesting transition from pulled fronts (that is, the general large time behavior is governed by the behavior far from the front) to pushed fronts (that is, the general large time behavior is governed by the behavior at the front) has been discovered, this transition taking place as the coefficient in front of the convection term moves around the value $k=2$.

\medskip 

\noindent \textbf{Motivation in applied sciences.} In our case, Eq. \eqref{eq1} features the opposite order between the exponents of the reaction and absorption terms with respect to the classical Fisher-KPP equation. This order of exponents is considered in a number of models arising in applied sciences. For example, as proposed in \cite{B17}, a model in population genetics involving selection against a completely recessive allele leads to a reaction term proportional to $u^3-u^2$. Another motivation comes from autocatalytic chemical reactions, where the competition between a nonlinear production mechanism and a lower-order removal process gives rise to reaction terms of the form $\alpha u^p-\beta u^q$ with $p>q$. In particular, a quadratic autocatalytic reaction coupled with linear degradation leads to the case $p=2$, $q=1$, provided that the concentration of the reactant is maintained constant, see for example \cite{P93}. The same quadratic nonlinearity $u^2-u$ may arise in the small-threshold approximation of the Zeldovich-Frank-Kamenetskii equation employed in the study of excitation waves, see \cite{IB08}.

Furthermore, the range $p>q$ can be physically interpreted as a process in which the growth mechanism dominates the absorption at high densities, such as in combustion processes where the heat production dominates the dissipative effects or in chemical reactions in which the production rate accelerates with the increase in concentration (a phenomenon occurring in chain reactions). Eq. \eqref{eq1} with $k=0$ (that is, without convection) arises as well in models mixing growth and diffusion, see for example \cite{Ba94, Ma10}. 

\medskip

\noindent \textbf{Mathematical precedents.} An analysis of existence of traveling wave solutions to the non-convective case of Eq. \eqref{eq1}, that is, with $k=0$, is performed in \cite{SHB05, HBS14}. Moreover, in these two works it is proved that the traveling wave solutions in the range $p>1>q$ play the role of threshold solutions separating between the vanishing regime (satisfied by general solutions lying below them) and the blow-up regime (satisfied by general solutions lying above them). A similar transition is established by the authors in \cite{IS25} in the case $p>q\geq1$, where the threshold is a stationary solution. A number of papers \cite{LH24, PS25, Zhang21, Zhang22} (see also the references therein) study the existence of isolated periodic traveling waves for generalized Burgers-Fisher-KPP equations with $p>q$, analogous to Eq. \eqref{eq1}.

The authors have considered Eq. \eqref{eq1}, with the non-singular range of exponents $p>q\geq1$ and $n\geq2$ in their previous works \cite{IS26a, IS26b}. In the former, a complete analysis of the traveling wave solutions is performed, employing dynamical systems techniques. In particular, it is shown that there exists a minimal admissible velocity $\widetilde{c}=kn+2\sqrt{p-q}$ for non-increasing traveling waves such that $u(-\infty)=1$, $u(\infty)=0$ and a maximal admissible velocity $\overline{c}$ (which is not explicit and follows from the analysis of a precise trajectory in a phase plane) for non-decreasing traveling waves such that $u(-\infty)=0$ and $u(\infty)=1$. The latter paper \cite{IS26b} deals with the large time behavior of solutions to Eq. \eqref{eq1}, proving that the solution stemming from the Heaviside function $H_0$ defined in \eqref{Heav} converges in speed and front to the non-decreasing traveling wave with maximal velocity $\overline{c}$, while the solution stemming from the function $1-H_0(x)$ belongs to the vanishing regime and converges to the non-increasing traveling wave with minimal velocity $\widetilde{c}=kn+2\sqrt{p-q}$. Moreover, in the former case of the Heaviside function $H_0$ and the solution $H$ stemming from it, a very interesting transition between the vanishing regime (that is, convergence to zero) and the spreading regime (that is, convergence to one) has been established, depending on the convection coefficient $k>0$. For $n=2$, $p=2$ and $q=1$, it is shown by means of a transformation that this transition can be mapped to the transition from pulled to pushed fronts derived in \cite{AHR25}.

After this exposition of precedents, we are ready to state our main results. 

\section{Main results}\label{sec.res}

Our first goal is to give a classification of traveling wave solutions to Eq. \eqref{eq1} in the range of exponents \eqref{range.exp}. A direct calculation shows that the profile $f$ of the wave solves the differential equation
\begin{equation}\label{TWODE}
	f''(\xi)=cf'(\xi)-knf^{n-1}(\xi)f'(\xi)-f^p(\xi)+f^q(\xi).
\end{equation}
In order to cope with the ranges of parameters where interfaces appear (see Theorem \ref{th.tailinterf} below), throughout the paper a traveling wave profile is a function 
$$
f\in C^1(\mathbb{R})\cap C^2(\{\xi\in\mathbb{R}: f(\xi)>0\}), 
$$ 
satisfying \eqref{TWODE} in its positivity set. Note that 
$$
(f'-cf+kf^n)'(\xi)=f^q(\xi)-f^p(\xi),
$$
hence the extensions by zero of the profiles outside their positivity set are indeed solutions to \eqref{eq1} in distributional sense.

In the previous work \cite{IS26a}, Eq. \eqref{TWODE} has been transformed into an autonomous dynamical system by the usual change of variable
\begin{equation}\label{oldchange}
	X(\xi)=f(\xi)>0, \quad Y(\xi)=f'(\xi)\in\real, \quad \xi\in\real.
\end{equation}
The transformation \eqref{oldchange} leads to the autonomous first order system
\begin{equation}\label{oldsyst}
	\left\{\begin{array}{ll}X'=Y, \\Y'=cY-knX^{n-1}Y-X^p+X^q.\end{array}\right.
\end{equation}
The alternative formulation \eqref{oldsyst} has been employed in order to classify the traveling waves of Eq. \eqref{eq1} for $n\geq2$ and $q\geq1$. In particular, the analysis performed in \cite{IS26a} consists in classifying the trajectories of the system \eqref{oldsyst} connecting its finite critical points  
\begin{equation*}
	P_1=(0,0), \quad P_2=(1,0).
\end{equation*}
It has also been shown in \cite{IS26a} that, for any $c\in\mathbb{R}$, the critical point $P_1$ is a non-hyperbolic critical point with a saddle-type behavior in the half-plane $\{X\geq0\}$ for $q>1$, respectively a (hyperbolic) saddle for $q=1$, possessing a unique trajectory contained in the unstable manifold and going out into the region $(X,Y)\in(0,\infty)^2$ and a unique trajectory contained in the stable manifold and reaching $P_1$ from the region $(X,Y)\in(0,\infty)\times(-\infty,0)$. On its turn, the critical point $P_2$ changes from an unstable node for $c\geq kn+2\sqrt{p-q}$, to an unstable focus for $c\in(kn,kn+2\sqrt{p-q})$, a stable focus for $c\in(kn-2\sqrt{p-q},kn)$ and a stable node for $c\in(-\infty,kn-2\sqrt{p-q}]$. Denoting by $l_c$, respectively $r_c$, the unique trajectory of the system \eqref{oldsyst} with velocity $c$ on the unstable manifold of $P_1$, respectively the unique trajectory of the system \eqref{oldsyst} with velocity $c$ on the stable manifold of $P_1$, we can thus define the \emph{critical velocities}
\begin{equation}\label{crit.vel}
\begin{split}
	&\overline{c}:=\sup\{c\in\real: l_c \ {\rm connects \ directly} \ P_1 \ {\rm to} \ P_2\},\\
	&\widetilde{c}:=\inf\{c\in\real: r_c \ {\rm connects \ directly} \ P_2 \ {\rm to} \ P_1\},
\end{split}
\end{equation}
where by \emph{direct connection} we understand that the whole trajectories $l_c$ and $r_c$, except for their endpoints $P_1$ and $P_2$, are contained in the strips $\{(0,1)\times(0,\infty)\}$ (for $l_c$), respectively $\{(0,1)\times(-\infty,0)\}$ (for $r_c$). The first result gives a classification of the traveling wave profiles $f$ to Eq. \eqref{eq1} such that $0\leq f\leq 1$. 
\begin{theorem}[Existence of traveling waves]\label{th.TWs}
Let $n$, $p$, $q$ and $k$ satisfy \eqref{range.exp}. 
	
(a) For any $c\in(-\infty,\overline{c}]$, there exists a unique (up to translations) traveling wave profile $f$ solution to Eq. \eqref{TWODE} with velocity $c$ such that 
\begin{equation*}
	\lim\limits_{\xi\to-\infty}f(\xi)=0, \quad \lim\limits_{\xi\to\infty}f(\xi)=1
\end{equation*}
and $f$ is non-decreasing on $\mathbb{R}$ and increasing whenever $0<f<1$. Moreover, $\overline{c}\geq-2\sqrt{p-q}$.

(b) For any $c\in[\widetilde{c},\infty)$, there exists a unique (up to translations) traveling wave profile $f$ solution to Eq. \eqref{TWODE} with velocity $c$ such that 
\begin{equation*}
	\lim\limits_{\xi\to-\infty}f(\xi)=1, \quad \lim\limits_{\xi\to\infty}f(\xi)=0
\end{equation*}
and $f$ is non-increasing on $\mathbb{R}$ and decreasing whenever $0<f<1$. 
\end{theorem}

A very interesting aspect related to the traveling wave profiles (either non-decreasing or non-increasing ones) is their behavior when they approach their zero level. Due to the linear diffusion term, in the standard range $n\geq2$, $p>q>1$ analyzed in \cite{IS26a}, all the traveling wave profiles are positive in $\real$. However, passing to either the fast convection range $n\in(0,1)$ or to the strong absorption range $q\in(0,1)$ leads to significant changes and the appearance of interfaces either to the right or to the left, in a striking contrast with the positivity valid for $n\geq1$ and $q\geq1$. In order to fix the terminology, we say that a traveling wave profile has an \emph{interface to the right} if 
$$
f(\xi_0)=f'(\xi_0)=0, \quad f(\xi)>0 \ {\rm for} \ \xi\in(\xi_0-\delta,\xi_0),
$$
for some $\xi_0\in\mathbb{R}$ and $\delta>0$ and an \emph{interface to the left} if
$$
f(\xi_0)=f'(\xi_0)=0, \quad f(\xi)>0 \ {\rm for} \ \xi\in(\xi_0,\xi_0+\delta),
$$
for some $\xi_0\in\mathbb{R}$ and $\delta>0$. The next result gives a complete classification of the interface or tail behaviors in the ranges of exponents included in \eqref{range.exp}.
\begin{theorem}[Classification of interfaces]\label{th.tailinterf}
Let $n$, $p$, $q$ and $k$ satisfy \eqref{range.exp}. 

(a) Let $f$ be a non-increasing traveling wave profile satisfying
$$
\lim\limits_{\xi\to-\infty}f(\xi)=1, \quad \lim\limits_{\xi\to\infty}f(\xi)=0.
$$
Then: 

$\bullet$ for $q\in(0,1)$ and $n\geq(q+1)/2$, the profile has an interface to the right with the local behavior 
\begin{equation}\label{rightint1}
f(\xi)\sim \left[K(\xi_0-\xi)\right]^{2/(1-q)}, \quad {\rm as} \ \ \xi\to\xi_0, \ \ \xi<\xi_0,
\end{equation}
where 
$$
K=\left\{\begin{array}{ll}\frac{1-q}{2}\sqrt{\frac{2}{q+1}}, & {\rm if} \ n>\frac{q+1}{2},\\[2mm] \frac{1-q}{4}\left(k+\sqrt{k^2+\frac{8}{q+1}}\right), & {\rm if} \ n=\frac{q+1}{2}.\end{array}\right.
$$

$\bullet$ for $n\in(0,1)$ and $n<(q+1)/2$, the profile $f$ has an interface to the right with the local behavior 
\begin{equation}\label{rightint2}
f(\xi)\sim[k(1-n)(\xi_0-\xi)]^{1/(1-n)}, \quad {\rm as} \ \xi\to\xi_0, \ \xi<\xi_0.
\end{equation}

$\bullet$ if $n\in(1,2)$ and $q\geq1$ then $f(\xi)>0$ for any $\xi\in\real$.

\medskip

(b) Let $f$ be an non-decreasing traveling wave profile satisfying 
$$
\lim\limits_{\xi\to-\infty}f(\xi)=0, \quad \lim\limits_{\xi\to\infty}f(\xi)=1.
$$
Then 

$\bullet$ if $q\in(0,1)$ and $0<n\leq q$, then $f(\xi)>0$ for any $\xi\in\real$. 

$\bullet$ if $q\in(0,1)$ and $q<n<(q+1)/2$, then $f$ has an interface to the left, with the local behavior
\begin{equation}\label{leftint1}
f(\xi)\sim\left[\frac{n-q}{kn}(\xi-\xi_0)\right]^{1/(n-q)}, \quad {\rm as} \ \xi\to\xi_0, \ \xi>\xi_0.
\end{equation}

$\bullet$ if $q\in(0,1)$ and $n\geq(q+1)/2$, then $f$ has an interface to the left, with the local behavior
\begin{equation}\label{leftint2}
	f(\xi)\sim \left[K(\xi-\xi_0)\right]^{2/(1-q)}, \quad {\rm as} \ \ \xi\to\xi_0, \ \ \xi>\xi_0,
\end{equation}
where 
$$
K=\left\{\begin{array}{ll}\frac{1-q}{2}\sqrt{\frac{2}{q+1}}, & {\rm if} \ n>\frac{q+1}{2},\\[2mm] \frac{1-q}{4}\left(-k+\sqrt{k^2+\frac{8}{q+1}}\right), & {\rm if} \ n=\frac{q+1}{2}.\end{array}\right.
$$
 
$\bullet$ if $n\in(0,2)$ and $q\geq1$ then $f(\xi)>0$ for any $\xi\in\real$.
\end{theorem}
For the readers' convenience, we gather in a table the interface and tail behaviors according to the ranges of exponents, recalling that the left interface applies to non-decreasing profiles and the right interface to non-increasing profiles.
\begin{table}[htbp]
	\centering
	\medskip
	\renewcommand{\arraystretch}{1.65}
	\begin{tabular*}{\linewidth}{@{\extracolsep{\fill}}lcc@{}}
		\hline
		\textbf{Range of exponents} & \textbf{Interface to the left} & \textbf{Interface to the right}\\
		\hline
		$0<n<q<1$ & No & $\frac{1}{1-n}$\\
		$n=q<1$ & No (exponential tail) & $\frac{1}{1-n}$\\
		$q<n<\frac{q+1}{2}$ & $\frac{1}{n-q}$ & $\frac{1}{1-n}$\\
		$n=\frac{q+1}{2}<1$ & $\frac{2}{1-q}$ & $\frac{2}{1-q}$\\
		$\frac{q+1}{2}<n,\quad q<1$ & $\frac{2}{1-q}$ & $\frac{2}{1-q}$\\
		\hline
		$0<n<1,\quad q\geq 1$ & No & $\frac{1}{1-n}$\\
		$n\geq 1,\quad q\geq 1$ & No & No\\
		\hline
	\end{tabular*}
\end{table}

As discussed above, the appearance of an interface is at a first glance unexpected when dealing with a semilinear heat equation. However, when $q\in(0,1)$ it has been shown in \cite{HV92} that instantaneous shrinking of supports of positive initial conditions takes place and thus interfaces on both sides are expected to appear. Nevertheless, as we see from the list of cases in Theorem \ref{th.tailinterf}, there is a mutual influence between the strength of the absorption effect and the velocity of the convection one. In some cases, a very fast convection (for example when $n\leq q$) does not allow for the left interface to appear and positivity is maintained. In some other cases (for example when $n\in(0,1)$ and $q>1$) the fast convection alone is sufficient to produce an interface to the right, despite the fact that the absorption would not produce such an effect. We believe that several cases of interfaces or positivity presented above are rather unexpected (and might seem counterintuitive) if not entering deeper into the mechanisms of convection and absorption. 

Note that the velocities $\widetilde{c}$ and $\overline{c}$ introduced in \eqref{crit.vel} (which are not explicit in general) are minimal, respectively maximal, in their corresponding classes of velocities of monotone traveling waves with values in $[0,1]$. Due to these optimizing properties, they play a fundamental role in the internal selection mechanisms of Eq. \eqref{eq1}. Our next result is dedicated to either establishing (in an explicit way) or estimating their values. 
\begin{theorem}[Critical velocities]\label{th.critvel}
Let $n$, $p$, $q$ and $k$ satisfy \eqref{range.exp}. Then we have: 

(a) For $n\in(1,2)$, 
$$
\widetilde{c}=kn+2\sqrt{p-q}, \quad  \overline{c}\in[-2\sqrt{p-q},kn-2\sqrt{p-q}].
$$ 

(b) For $n\in(0,1)$, 
$$
\overline{c}=kn-2\sqrt{p-q}, \quad \widetilde{c}\geq kn+2\sqrt{p-q}.
$$ 
In particular, when $k\geq2\sqrt{p-q}/(1-n)$, then the inequality $\widetilde{c}>kn+2\sqrt{p-q}$ is strict. Furthermore, if we consider $\overline{c}$ and $\widetilde{c}$ as functions of $k>0$ (fixing the other parameters), we have the following asymptotic limits:
\begin{equation}\label{asympt.vel}
\lim\limits_{k\to\infty}(\overline{c}(k)-k)=0, \quad {\rm for} \ n\in(1,2),\qquad
\lim\limits_{k\to\infty}(\widetilde{c}(k)-k)=0, \quad {\rm for} \ n\in(0,1).
\end{equation}
\end{theorem}

\noindent \textbf{Remark.} In the limiting case $n=1$, it readily follows from the translation given in \cite{IS26a} that both optimal velocities are exact, more precisely
$$
\overline{c}=k-2\sqrt{p-q}, \quad \widetilde{c}=k+2\sqrt{p-q}.
$$

The outcome of Theorem \ref{th.critvel} reveals another very sharp difference between the slow and fast convection ranges. Indeed, while the result for $n\in(1,2)$ remains the same as for $n>2$ (as resulting from \cite{IS26b}), in the fast convection range $n\in(0,1)$ there is a striking interchange of roles between $\overline{c}$ and $\widetilde{c}$. Indeed, if $n\in(0,1)$, the maximal velocity of the non-decreasing profiles is the explicit one, while the minimal velocity of the non-increasing wave profiles $\widetilde{c}$, that was always equal to $kn+2\sqrt{p-q}$ when $n\geq2$, can now be strictly bigger, as shown in the statement of Theorem \ref{th.critvel}. We shall see that this interchange is actually the effect of a duality transformation between the two ranges of slow and fast convection, see Section \ref{sec.fastconv}. Note that one of the critical velocities (the exact one) is determined precisely by the linearization of the system \eqref{oldsyst} at $P_2=(1,0)$, while the other is determined by the global connection, and these roles are interchanged from $n>1$ to $n<1$. We gather the information given in Theorem \ref{th.critvel} in the following table: 
\[
\begin{array}{c|c|c}
	\text{Exponent} & \text{Increasing wave profile} & \text{Decreasing wave profile}\\ \hline
	0<n<1 & \overline{c}=kn-2\sqrt{p-q} & \widetilde{c}=k+o(1),\quad \widetilde{c}>k\\
	n>1 & \overline{c}=k-o(1),\quad \overline{c}<k & \widetilde{c}=kn+2\sqrt{p-q}
\end{array}
\]

Let us recall that a solution satisfying $u(x,t)\to0$ as $t\to\infty$ is usually said to belong to the \emph{vanishing regime}, while a solution satisfying $u(x,t)\to1$ as $t\to\infty$ is said to belong to the \emph{spreading regime}. Note that, in the case of non-decreasing wave profiles, the spreading regime corresponds to velocities $c>0$ and the vanishing regime to velocities $c<0$. Recalling the non-explicit critical velocity $\overline{c}$ defined in \eqref{crit.vel}, we note that, if $n$, $p$ and $q$ are fixed, its sign depends on the coefficient $k$. Thus, a transition from vanishing to spreading at the level of non-decreasing traveling waves takes place, governed by the strength of the convection term. 
\begin{theorem}\label{th.transition}
	Let $n$, $p$, $q$ as in \eqref{range.exp}. Then, there exists
	\begin{equation*}
		 k^*(n,p,q)\geq\frac{2\sqrt{p-q}}{n}
	\end{equation*}
	such that $\overline{c}<0$ if $k<k^*(n,p,q)$, $\overline{c}=0$ if $k=k^*(n,p,q)$ and $\overline{c}>0$ if $k>k^*(n,p,q)$. Furthermore, if either $n\in(1,2)$ and $n\leq(q+1)/2$ or $n\in(0,1)$ (without further restrictions), then $k^*(n,p,q)=2\sqrt{p-q}/n$.
	\end{theorem}
The result of Theorem \ref{th.transition} is in a strong contrast with the behavior of solutions to Eq. \eqref{eq1} without convection, that is, with $k=0$. It is an easy byproduct of the analysis in \cite{IS25, IS26a} and comparison that, for $k=0$, any solution $u$ with initial condition $u_0$ such that 
$$
0\leq u_0(x)\leq 1, \quad \lim\limits_{x\to-\infty}u_0(x)=0, \quad \lim\limits_{x\to\infty}u_0(x)=1
$$ 
belongs to the vanishing regime, while we have just seen that there exist traveling waves belonging to the spreading regime for $k$ sufficiently large. Thus, we can observe in Theorem \ref{th.transition} the full strength of the competition between the convection and the reaction terms, whose outcome depends in an essential way on the magnitude of the coefficient $k$. 

Proofs of Theorems \ref{th.TWs} and \ref{th.transition} are given in \cite{IS26a, IS26b} for the range $n\geq2$ and $p>q\geq1$, strongly relying on the detailed analysis of the phase-plane associated to the system \eqref{oldsyst}. However, in our case these proofs require the vector field
$$
F(X,Y)=(Y,cY-knX^{n-1}Y-X^p+X^q)
$$
of the system \eqref{oldsyst} to be at least of class $C^1$, and it is obvious that for either $n<2$ (with the exception of $n=1$) or $q<1$ this $C^1$-regularity is lost. Thus, we shall prove in the next sections, by means of suitable transformations and different alternative formulations, that we can also reduce the work in the range \eqref{range.exp} to the analysis of phase-plane systems that are orbitally equivalent to \eqref{oldsyst}. We devote Section \ref{sec.notfast} to the range $n\in(1,2)$ and $q\geq1$, while the fast convection range $n\in(0,1)$ is considered in Sections \ref{sec.fastconv} and \ref{sec.qsmall1}, in the former with $q\geq1$ and in the latter with $q\in(0,1)$. Finally, the main results stated above are proved in Section \ref{sec.proof}.

\section{The range $n\in(1,2)$ and $q\geq1$}\label{sec.notfast}

As explained in the previous section, our approach to the singular range of parameters \eqref{range.exp} consists in the identification of different transformations, leading to systems that are orbitally equivalent (in the region $\{X>0\}$) to the system \eqref{oldsyst} and thus proving that the analysis performed in \cite{IS26a, IS26b} remains valid also in the range \eqref{range.exp}. These transformations and the consequent alternative formulations of Eq. \eqref{TWODE} will actually vary depending on the term in \eqref{oldsyst} where the $C^1$-regularity is missed (particularly in a neighborhood of $P_1=(0,0)$).

We thus focus in this first specialized section on the range $n\in(1,2)$. As we shall see, besides its own interest, the forthcoming analysis will be also helpful for studying later the fast convection range $n\in(0,1)$. As mentioned above, we have to introduce different transformations than \eqref{oldchange}, and in fact the analysis splits according to the relative positions of $n$ and $q$. 

\subsection{The case $n\leq q$}\label{subsec.small}

Assume throughout this section that $n\in(1,2)$ and $q\geq n$, which also implies, together with \eqref{range.exp}, that $p>n$. We introduce the change of variable 
\begin{equation}\label{change1}
	\overline{X}(\xi):=f^{n-1}(\xi), \quad \overline{Y}(\xi):=\frac{f'(\xi)}{f(\xi)},
\end{equation}
well defined at points where $f(\xi)>0$. By replacing 
$$
f'(\xi)=\overline{Y}(\xi)f(\xi), \quad f''(\xi)=\big[\overline{Y}'(\xi)+\overline{Y}^2(\xi)\big]f(\xi)
$$ 
in \eqref{TWODE} and performing easy calculations, we arrive to the autonomous system (where we omit for simplicity the independent variable $\xi$ from the writing)
\begin{equation}\label{syst1}
\left\{\begin{array}{ll}\overline{X}'=(n-1)\overline{X}\overline{Y},\\
\overline{Y}'=c\overline{Y}-\overline{Y}^2-kn\overline{X}\overline{Y}-\overline{X}^{(p-1)/(n-1)}+\overline{X}^{(q-1)/(n-1)}.\end{array}\right.
\end{equation}
Note that the condition $q\geq n$ guarantees the $C^1$-regularity of the vector field of the system \eqref{syst1}. Assume $c\neq0$. A simple analysis shows that the system \eqref{syst1} has the critical points 
$$
Q_0=(0,0), \quad Q_c=(0,c), \quad Q_1=(1,0),
$$
while the line $\overline{X}=0$ is invariant for its flow. Since in our setting $\overline{X}>0$, we restrict our analysis to the half-plane $\{\overline{X}>0\}$. The next technical results gather the local analysis of the critical points. Let us mention that the case $c=0$ is left aside due to its technicality, but can be treated analogously as in \cite[Appendix]{IS26a} (we omit the details here). However, for the sake of completeness, we give an independent argument for existence and uniqueness of the trajectories $l_c$ and $r_c$ including also $c=0$ in the proof of Theorem \ref{th.TWs}, see Section \ref{sec.proof}.
\begin{lemma}\label{lem.syst1}
(a) If $c>0$, the critical point $Q_0$ has a one-dimensional unstable manifold contained in the invariant line $\{\overline{X}=0\}$ and a unique one-dimensional center manifold of equation
\begin{equation}\label{cmf0}
\overline{Y}=-\frac{1}{c}\overline{X}^{(q-1)/(n-1)}+o\bigg(\overline{X}^{(q-1)/(n-1)}\bigg), \quad {\rm as} \ \overline{X}\to0,
\end{equation}
with stable direction of the flow. If $c<0$, the stability of the two manifolds is reversed.

(b) The critical point $Q_c$ is a saddle point. For $c>0$, its one-dimensional stable manifold is included in the invariant line $\{\overline{X}=0\}$, while its one-dimensional unstable manifold is tangent to the line 
\begin{equation}\label{line1}
\overline{Y}=\left\{\begin{array}{ll}c-k\overline{X}, & {\rm if} \ q>n,\\ c-\left(k-\frac{1}{nc}\right)\overline{X}, & {\rm if} \ q=n. \end{array}\right.
\end{equation}
If $c<0$ the stability of the two manifolds is reversed.
\end{lemma}
\begin{proof}
(a) Assume $c>0$. The linearization of the system \eqref{syst1} in a neighborhood of $Q_0$ has the matrix 
$$
M(Q_0)=\begin{pmatrix}
	0 & 0 \\
	\chi_{\{q=n\}} & c
\end{pmatrix},
$$
with eigenvalues $\lambda_1=0$ and $\lambda_2=c$, where the notation $\chi_{\{q=n\}}$ designs an entry which is equal to one if $q=n$ and zero otherwise. The eigenvector associated to $\lambda_2$ is $e_2=(0,1)$, and the invariance of the line $\overline{X}=0$ implies that the one-dimensional unstable manifold of $Q_0$ is contained in this line, according to its uniqueness \cite[Theorem 3.2.1]{GH}. For the center manifold, we apply the theory in \cite[Section 2.5]{Carr} in order to look for its first order approximation. For $q>n$, let $\overline{Y}=h(\overline{X})$ be a center manifold of the critical point $Q_0$. We require this manifold to be invariant to the flow of the system \eqref{syst1}, which implies 
$$
(n-1)\overline{X}h(\overline{X})h'(\overline{X})=ch(\overline{X})-h^2(\overline{X})-kn\overline{X}h(\overline{X})-\overline{X}^{(p-1)/(n-1)}+\overline{X}^{(q-1)/(n-1)},
$$
or, equivalently,
$$
h(\overline{X})\big[(n-1)\overline{X}h'(\overline{X})+h(\overline{X})+kn\overline{X}-c\big]=\overline{X}^{(q-1)/(n-1)}-\overline{X}^{(p-1)/(n-1)}.
$$
Since $p>q$ and $h$ is of class $C^1$, we directly arrive to \eqref{cmf0} by letting $\overline{X}\to0^+$. For $q=n$, the previous calculation remains correct, but the first order expansion can be obtained directly from the tangency to the eigenvector $e_1=(-c,1)$ associated to the eigenvalue $\lambda_1=0$. Moreover, replacing the expression of \eqref{cmf0} into the first equation of the system \eqref{syst1} (in view of the general approach given in \cite[Section 2.4]{Carr}), we find
$$
\overline{X}'=-\frac{n-1}{c}\overline{X}^{(q+n-2)/(n-1)}+o\bigg(\overline{X}^{(q+n-2)/(n-1)}\bigg),
$$
whose sign is exactly the opposite of the sign of $c$ in a sufficiently small right-neighborhood of $Q_0$. This implies that the direction of the flow on the center manifold \eqref{cmf0} is stable for $c>0$ and unstable for $c<0$. Since the two manifolds have opposite direction of the flow (both for $c>0$ and for $c<0$), the theory in \cite[Section 3]{Sij} ensures the uniqueness of the center manifold, completing the proof. 

\medskip 

(b) The linearization of the system \eqref{syst1} in a neighborhood of $Q_c$ has the matrix
$$
M(Q_c)=\begin{pmatrix}
	(n-1)c & 0 \\
	-knc+\chi_{\{q=n\}} & -c
\end{pmatrix},
$$
where $\chi_{\{q=n\}}$ is an indicator which is equal to one if $q=n$ and to zero if $q>n$. The critical point $Q_c$ is then a saddle point for any $c\neq0$. For $c>0$, the eigenvectors corresponding to the two eigenvalues $\lambda_1=(n-1)c>0$ and $\lambda_2=-c<0$ are
$$
e_1=\left(1,-k+\frac{\chi_{\{q=n\}}}{nc}\right), \quad e_2=(0,1),
$$
and it follows that the stable manifold (which is unique according to \cite[Theorem 3.2.1]{GH}) is contained in the invariant $\overline{Y}$-axis, while the unstable manifold has the first order expansion
$$
\overline{Y}=c+\left(-k+\frac{\chi_{\{q=n\}}}{nc}\right)\overline{X}+o(\overline{X}),
$$
as $\overline{X}\to0$, which implies the tangency to the line given in \eqref{line1}, as claimed. For $c<0$ the role of the stable and the unstable manifold is reversed, as well as the signs of the eigenvalues $(n-1)c$ and $-c$, and the rest of the proof is totally analogous.
\end{proof}
We consider next the remaining cases in this range.

\subsection{The case $n>q>1$}\label{subsec.large}

We note that the previous analysis based on the change of variable \eqref{change1} is no longer useful if $n>q$, since the vector field of the system \eqref{syst1} is not $C^1$ in this case. We thus introduce a new change (keeping the same notation as in \eqref{change1})
\begin{equation}\label{change2}
	\overline{X}(\xi):=f^{q-1}(\xi), \quad \overline{Y}(\xi):=\frac{f'(\xi)}{f(\xi)}, 
\end{equation}
again defined at points where $f(\xi)>0$. A similar calculation as in the previous subsection leads to the autonomous system
\begin{equation}\label{syst2}
	\left\{\begin{array}{ll}\overline{X}'=(q-1)\overline{X}\overline{Y},\\
		\overline{Y}'=c\overline{Y}-\overline{Y}^2-kn\overline{X}^{(n-1)/(q-1)}\overline{Y}-\overline{X}^{(p-1)/(q-1)}+\overline{X}.\end{array}\right.
\end{equation}
The condition $1<q<n$ guarantees the $C^1$-regularity of the vector field of the system \eqref{syst2}. Assume $c\neq0$. A simple analysis shows that the system \eqref{syst2} has the same critical points 
$$
Q_0=(0,0), \quad Q_c=(0,c), \quad Q_1=(1,0),
$$
as the system \eqref{syst1}, while the line $\overline{X}=0$ is still invariant for its flow. We thus restrict our analysis to the half-plane $\{\overline{X}>0\}$. The next technical result deals with the local analysis of the flow in the neighborhood of the critical points $Q_0$ and $Q_c$.
\begin{lemma}\label{lem.syst2}
(a) If $c>0$, the critical point $Q_0$ has a one-dimensional unstable manifold contained in the invariant line $\{\overline{X}=0\}$ and a unique one-dimensional center manifold of equation
	\begin{equation}\label{cmf0bis}
		\overline{Y}=-\frac{1}{c}\overline{X}+o(\overline{X}), \quad {\rm as} \ \overline{X}\to0,
	\end{equation}
with stable direction of the flow. If $c<0$, the stability of the two manifolds is reversed.
	
(b) The critical point $Q_c$ is a saddle point. For $c>0$, its one-dimensional stable manifold is included in the invariant line $\{\overline{X}=0\}$, while its one-dimensional unstable manifold is tangent to the line 
	$$
	\overline{Y}=c+\frac{1}{qc}\overline{X}.
	$$
If $c<0$ the stability of the two manifolds is reversed.
\end{lemma}
The proof is very similar (and even simpler) to the one of Lemma \ref{lem.syst1} and we will skip some details.
\begin{proof}
(a) The linearization of the system \eqref{syst2} in a neighborhood of $Q_0$ has the matrix
$$
M(Q_0)=\begin{pmatrix}
	0 & 0 \\
	1 & c
\end{pmatrix},
$$
thus the trajectory contained in the one-dimensional manifold (stable or unstable, according to the sign of $c$) corresponding to the eigenvalue $\lambda_2=c$ is contained in the invariant line $\{\overline{X}=0\}$. As for the center manifold, we note that the eigenvector corresponding to the eigenvalue $\lambda_1=0$ is $e_1=(-c,1)$, hence any center manifold is tangent to $e_1$ and satisfies \eqref{cmf0bis}. According to the theory in \cite[Section 2.4]{Carr}, we replace \eqref{cmf0bis} in the first equation of the system \eqref{syst2} and find 
$$
\overline{X}'=-\frac{q-1}{c}\overline{X}^2+o(\overline{X}^2),
$$
whose sign is again the opposite as the sign of $c$ in a sufficiently small right-neighborhood of $Q_0$. Since the direction of the flow on the center manifold and on the either stable or unstable manifold of $Q_0$ are opposite, \cite[Section 3]{Sij} guarantees the uniqueness of the center manifold, completing the proof.

\medskip 

(b) Since the linearization of the system \eqref{syst2} in a neighborhood of $Q_c$ has the matrix
$$
M(Q_c)=\begin{pmatrix}
	(q-1)c & 0 \\
	1 & -c
\end{pmatrix},
$$
the proof follows by simply calculating the eigenvectors $e_1=(qc,1)$ and $e_2=(0,1)$. 
\end{proof}

\subsection{The limiting case $q=1$}\label{subsec.q1}

Let us fix now $q=1$ and assume first that $p\geq n$. We then employ the system \eqref{syst1}, which reads 
\begin{equation}\label{systq1}
	\left\{\begin{array}{ll}\overline{X}'=(n-1)\overline{X}\overline{Y},\\
		\overline{Y}'=c\overline{Y}-\overline{Y}^2-kn\overline{X}\overline{Y}-\overline{X}^{(p-1)/(n-1)}+1,\end{array}\right.
\end{equation}
and its vector field is $C^1$-regular. In this case, the critical points of the system are 
\begin{equation}\label{ypm}
Q_{\pm}:=\left(0,y_{\pm}\right), \quad Q_1:=(1,0), \quad y_{\pm}:=\frac{c\pm\sqrt{c^2+4}}{2}.
\end{equation}
The analysis of the critical points $Q_{\pm}$ leads to the following result. 
\begin{lemma}\label{lem.q1}
The critical points $Q_{\pm}$ are both saddle points. The stable manifold of the critical point $Q_{+}$ and the unstable manifold of the critical point $Q_{-}$ are contained in the invariant line $\{\overline{X}=0\}$, while the unstable manifold of the critical point $Q_+$ and the stable manifold of the critical point $Q_{-}$ connect to the region $\overline{X}>0$.
\end{lemma}
\begin{proof}
The linearization of the system \eqref{systq1} in a neighborhood of the critical points $Q_{\pm}$ has the matrix 
$$
M(Q_{\pm})=\begin{pmatrix}
	(n-1)y_{\pm} & 0 \\
	-kny_{\pm}-\chi_{\{p=n\}} & c-2y_{\pm}
\end{pmatrix},
$$
where $\chi_{\{p=n\}}$ is an indicator with value one if $p=n$ and value zero if $p>n$. The eigenvalues of the matrix $M_{Q_{\pm}}$ are 
$$
\lambda_1^{\pm}=(n-1)y_{\pm}, \quad \lambda_2^{\pm}=\mp\sqrt{c^2+4}=c-2y_{\pm}.
$$
Since 
$$
y_+>0, \quad y_{-}<0, \quad c\in\mathbb{R},
$$
we readily deduce that both critical points $Q_{\pm}$ are saddle points. Moreover, the eigenvector corresponding to the eigenvalue $\lambda_2^{\pm}$ is $(0,1)$, hence the trajectory corresponding to it is contained in the line $\{\overline{X}=0\}$ due to its invariance for the system \eqref{systq1}. The eigenvector corresponding to the eigenvalue $\lambda_1^{\pm}$ is 
$$
e_1=\left(1,-\frac{kny_{\pm}+\chi_{\{p=n\}}}{(n+1)y_{\pm}-c}\right).
$$
It follows then that the trajectories contained in the unstable manifold of $Q_+$, respectively the stable manifold of $Q_{-}$, enter (respectively come from) the region $\overline{X}>0$ with the first order approximation 
$$
\overline{Y}=y_{\pm}-\frac{kny_{\pm}+\chi_{\{p=n\}}}{(n+1)y_{\pm}-c}\overline{X}+o(\overline{X}),
$$
as $\overline{X}\to0$, completing the proof.
\end{proof}
In the opposite case $p<n$ (still with $q=1$) we introduce a third change of variable 
\begin{equation}\label{change3}
\overline{X}(\xi):=f^{p-1}(\xi), \quad \overline{Y}(\xi):=\frac{f'(\xi)}{f(\xi)},
\end{equation}
which leads to the system 
\begin{equation}\label{systq1bis}
	\left\{\begin{array}{ll}\overline{X}'=(p-1)\overline{X}\overline{Y},\\
		\overline{Y}'=c\overline{Y}-\overline{Y}^2-kn\overline{X}^{(n-1)/(p-1)}\overline{Y}-\overline{X}+1.\end{array}\right.
\end{equation}
Once again, the critical points of the system \eqref{systq1bis} are the same points $Q_{\pm}$ and $Q_1$ given by \eqref{ypm} and Lemma \ref{lem.q1} remains valid in this case (we omit the straightforward details). 

\subsection{Correspondence between the traveling wave trajectories}\label{subsec.equiv}

Let $1<n<2$ and $q\geq1$. This section completes the proof of the equivalence of the traveling wave trajectories between the systems \eqref{oldsyst}, with variables $(X,Y)=(f,f')$, and the systems \eqref{syst1}, \eqref{syst2}, \eqref{systq1} and \eqref{systq1bis} in variables $(\overline{X},\overline{Y})$ introduced, throughout the transformations \eqref{change1}, \eqref{change2} or \eqref{change3} (depending on the relative positions of the exponents $n$, $p$, $q$), in the previous sections. This equivalence allows to overcome the problem of the lack of $C^1$-regularity of the vector field of the system \eqref{oldsyst}. 

Despite the fact that we are dealing with three different changes of variable, we can put together these cases in the forthcoming lines. Indeed, the changes of variables introduced in \eqref{change1}, \eqref{change2} and \eqref{change3} can be written as
\begin{equation}\label{changeunif}
(\overline{X},\overline{Y})=\left(X^a,\frac{Y}{X}\right),\qquad
(X,Y)=\left(\overline{X}^{1/a},\overline{X}^{1/a}\overline{Y}\right),
\end{equation}
where $a=\min\{n-1,q-1\}$ for $q>1$, and $a=\min\{n-1,p-1\}$ for $q=1$. Since \(a>0\), this change is a smooth diffeomorphism between the open half-planes $\{X>0\}$ and $\{\overline{X}>0\}$, preserving the independent variable \(\xi\). Thus, the original and transformed systems are smoothly conjugate in these half-planes and, in particular, near the equilibria \(P_2=(1,0)\) and \(Q_1=(1,0)\).

It remains to analyze the equivalence in a neighborhood of the critical point \(P_1=(0,0)\) of the initial system \eqref{oldsyst}. The inverse transformation (that is, from $(\overline{X},\overline{Y})$ to $(X,Y)$) extends continuously to \(\overline{X}=0\), since every point \((0,\overline{Y})\) is mapped into \(P_1\). It is the coordinate \(\overline{Y}\) the one that distinguishes different ways in which an interior trajectory can approach the same equilibrium \(P_1\). To see that this description accounts for every interior trajectory tending to \(P_1\), let us pick such a trajectory, that is, $(X,Y)\to(0,0)$ along it. Recalling that, in all the cases contained in \eqref{changeunif}, $\overline{Y}=Y/X$, we readily find that along such a trajectory we can write the second equation of the system \eqref{oldsyst} as
\begin{equation}\label{equnif}
\overline{Y}'=-\overline{Y}^2+(c-knX^{n-1})\overline{Y}+X^{q-1}-X^{p-1}.
\end{equation}
For $X\in(0,X_0)$ with $X_0>0$ fixed, there is $M>0$ sufficiently large (depending on $X_0$) such that the right-hand side of \eqref{equnif} is negative whenever \(|\overline{Y}|\geq M\). It follows that the lines \(\{\overline{Y}=\pm M\}\) can be crossed only downwards. 

Assume next that the trajectory under consideration has the coordinate $\overline{Y}=Y/X$ unbounded. We deduce from the previous considerations that \(\overline{Y}\) would have to remain in the region \(\{|\overline{Y}|\geq M\}\) for $\xi$ sufficiently large (that is, on a terminal curve segment of its trajectory). On that segment \(X'=Y=X\overline{Y}\) has a fixed sign and we infer from the inverse function theorem that we can invert $X$ in the system \eqref{oldsyst} with respect to the independent variable to get
\begin{equation}\label{equnifinv}
\frac{dY}{dX}=c-knX^{n-1}+\frac{X^{q-1}-X^{p-1}}{\overline{Y}}.
\end{equation}
The right-hand side of \eqref{equnifinv} is bounded. Since \(Y\to0\) as \(X\to0\), an integration gives \(Y=O(X)\), contradicting the assumed unboundedness of \(\overline{Y}=Y/X\).

We have thus proved that \(\overline{Y}\) is bounded for any trajectory of the system \eqref{oldsyst} approaching the critical point $P_1=(0,0)$. Since \((\log X)'=\overline{Y}\) is bounded, the limit \(X(\xi)\to0\) is attained only as either \(\xi\to+\infty\) or \(\xi\to-\infty\). We next prove that \(\overline{Y}\) has a limit as well. Assume for contradiction that this is not the case. Since $\overline{X}\to0$ whenever $X\to0$, it follows that 
the right-hand side of the equation satisfied by $\overline{Y}'$ in any of the systems \eqref{syst1}, \eqref{syst2}, \eqref{systq1} and \eqref{systq1bis} converges uniformly (taking into account the already established boundedness of $\overline{Y}$) to 
$$
g(\overline{Y})=\begin{cases}\overline{Y}(c-\overline{Y}),& {\rm if} \ q>1,\\1+c\overline{Y}-\overline{Y}^2,& {\rm if} \ q=1.\end{cases}
$$
Since, as assumed,
$$
\liminf\limits_{\xi\to\pm\infty}\overline{Y}(\xi)<\limsup\limits_{\xi\to\pm\infty}\overline{Y}(\xi),
$$
a simple oscillation argument leads to a contradiction. Indeed, one could choose a level strictly between these upper and lower limits at which \(g(\overline{Y})\ne0\). That level would have to be crossed in both directions arbitrarily close to the end of the trajectory, while the differential equation fixes the direction of every such crossing, leading to a contradiction. Thus \(\overline{Y}\) converges and its limit is necessarily a zero of the function \(g\).

For \(q>1\) and \(c\ne0\), the two possible boundary limits are therefore \(Q_c=(0,c)\) and \(Q_0=(0,0)\). By Lemmas \ref{lem.syst1} and \ref{lem.syst2}, the corresponding interior branches satisfy, in the original variables,
\[
Y\sim cX\quad\text{at }Q_c,\qquad Y\sim-\frac1cX^q\quad\text{at }Q_0.
\]
For \(q=1\), the boundary limits are \(Q_\pm=(0,y_\pm)\), where \(y_\pm=(c\pm\sqrt{c^2+4})/2\). Lemma \ref{lem.q1} identifies the branch leaving \(P_1\) with the interior branch at \(Q_+\), for which \(Y\sim y_+X\), and the branch entering \(P_1\) with the interior branch at \(Q_-\), for which \(Y\sim y_-X\). In each case, a connection between a boundary equilibrium and \(Q_1\) thus represents a traveling-wave trajectory with endpoints \(P_1\) and \(P_2\), with the same orientation and with the asymptotic behavior specified above, completing the proof of the equivalence of the traveling wave trajectories.

\medskip 

The previous equivalence shows that we can just extend all the results regarding traveling wave profiles in \cite{IS26a} and \cite{IS26b} to the range $n\in(1,2)$, completing the analysis of the case under consideration.

\section{The fast convection range $n\in(0,1)$, $q\geq1$. A self-map}\label{sec.fastconv}

In this range none of the previous systems have $C^1$-regular vector fields, thus we have to introduce a different change of variable adapted to the range $n<1$. In fact, as we shall see below, a transformation mapping the range $n>1$ to the range $n<1$ and viceversa is available, as introduced in \cite[Section 4]{dPS00}.

Let us start from the differential equation \eqref{TWODE} and introduce the transformation
\begin{equation}\label{eq.transf}
g(\eta)=f^n(\xi), \quad \frac{d\eta}{d\xi}=\sqrt{n}f^{n-1}(\xi),
\end{equation}
where $n$ is the exponent of the convection term. A calculation employing the chain rule gives
\begin{equation}\label{deriv1}
g'(\eta)=\frac{nf^{n-1}(\xi)f'(\xi)}{\sqrt{n}f^{n-1}(\xi)}=\sqrt{n}f'(\xi), 
\end{equation}
and differentiating again we have
\begin{equation}\label{deriv2}
g''(\eta)=\frac{\sqrt{n}f''(\xi)}{\sqrt{n}f^{n-1}(\xi)}=f^{1-n}(\xi)f''(\xi).
\end{equation}
We multiply next \eqref{TWODE} by $f^{1-n}(\xi)$ and, taking into account \eqref{eq.transf}, \eqref{deriv1} and \eqref{deriv2}, we are left with the differential equation 
\begin{equation}\label{TWODEtransf}
g''(\eta)=\left(-k\sqrt{n}+\frac{c}{\sqrt{n}}g^{(1-n)/n}(\eta)\right)g'(\eta)-g^{(p+1-n)/n}(\eta)+g^{(q+1-n)/n}(\eta).
\end{equation}
Let us observe that, if we introduce the new exponents and coefficients
\begin{equation}\label{transf1}
	(n_1,p_1,q_1,c_1,k_1)=\left(\frac{1}{n},\frac{p+1-n}{n},\frac{q+1-n}{n},-k\sqrt{n},-c\sqrt{n}\right),
\end{equation}
the equation \eqref{TWODEtransf} identifies exactly with \eqref{TWODE} in these new parameters. In this way, we obtain a general self-map transforming \eqref{TWODE} into itself. In particular, note that, if $n<1$, then $n_1=1/n>1$, hence the self-map interchanges the fast convection and the slow convection ranges. Moreover, this transformation also interchanges the velocity of the wave with the convection coefficient.

Introducing next the new variables 
\begin{equation}\label{changefast1}
U(\eta):=f^{1-n}(\xi)=g^{n_1-1}(\eta), \quad V(\eta):=\sqrt{n}f^{-n}(\xi)f'(\xi)=\frac{g'(\eta)}{g(\eta)},
\end{equation}
where $\eta$ is the independent variable defined implicitly in \eqref{eq.transf}, we arrive at the system 
\begin{equation}\label{systfast1}
\left\{\begin{array}{ll}\dot{U}=\frac{1-n}{n}UV,\\ \dot{V}=-k\sqrt{n}V-V^2+\frac{c}{\sqrt{n}}UV-U^{(p+1-2n)/(1-n)}+U^{(q+1-2n)/(1-n)},\end{array}\right.
\end{equation}
which is exactly the system \eqref{syst1} corresponding to the exponents and coefficients given in \eqref{transf1}. Note that $q_1>n_1>1$, $p_1>p>1$, $q_1>q\geq1$, $c_1<0$, hence this system is orbitally equivalent in the open half-plane (as shown in Section \ref{subsec.equiv}) with the system \eqref{oldsyst} whose trajectories of interest are classified in \cite{IS26a}. Let us also note that the conditions 
$$
n_1<p_1+q_1+1, \quad c_1<k_1n_1, \quad c_1<k_1n_1-2\sqrt{p_1-q_1}
$$ 
which limit different behaviors in the analysis of the phase plane of the system \eqref{oldsyst} in \cite{IS26a} are mapped by \eqref{transf1} into 
$$
n<p+q+1, \quad c<kn, \quad c<kn-2\sqrt{p-q}.
$$
Since \eqref{transf1} imposes $c_1<0$, we cover up to now only half of the possible wave velocities. However, if we further let
$$
\overline{\eta}:=-\eta, \quad \overline{V}:=-V
$$
in the system \eqref{systfast1}, we simply change the signs of the first and third terms in the right-hand side of the second equation of \eqref{systfast1} and thus in \eqref{transf1} we now have $c_1=k\sqrt{n}$, $k_1=c\sqrt{n}$ and we cover also velocities $c_1>0$. 
Let us finally observe that 
\begin{equation}\label{ineq.fast}
n_1-\frac{q_1+1}{2}=\frac{1}{n}-\frac{q+1}{2n}=\frac{1-q}{2n}\leq0,
\end{equation}
whence $n_1\leq(q_1+1)/2$. In the transformed system \eqref{syst1} (equivalent to \eqref{oldsyst}), we are thus in the case when \cite[Theorem 3.4]{IS26b} is in force.

\medskip 

\noindent \textbf{Right interface and left tail behavior}. A rather unexpected result in the range $n\in(0,1)$, $q\geq1$ is that the non-increasing traveling wave profiles present an interface to the right, while the non-decreasing ones are positive in $\mathbb{R}$. More precisely, we have 
\begin{lemma}\label{lem.interfright}
Let $n\in(0,1)$, $q\geq1$ and $f$ be a traveling wave profile such that 
	$$
	\lim\limits_{\xi\to-\infty}f(\xi)=1, \quad \lim\limits_{\xi\to\infty}f(\xi)=0,
	$$
and $f$ is non-increasing. Then $f$ has an interface at a point $\xi_0\in\real$ with the precise local behavior
\begin{equation}\label{rightinterf}
f(\xi)\sim[k(1-n)(\xi_0-\xi)]^{1/(1-n)}, \quad {\rm as} \ \xi\to\xi_0, \ \xi<\xi_0.
\end{equation}
On the contrary, if $f$ is a non-decreasing traveling wave profile satisfying 
$$
\lim\limits_{\xi\to-\infty}f(\xi)=0, \quad \lim\limits_{\xi\to\infty}f(\xi)=1,
$$
then $f(\xi)>0$ for any $\xi\in(-\infty,\infty)$ and presents an algebraic tail 
\begin{equation}\label{lefttail}
f(\xi)\sim\left[\frac{q-n}{kn}(-\xi)\right]^{-1/(q-n)}, \quad {\rm as} \ \xi\to-\infty.
\end{equation}
\end{lemma}
\begin{proof}
Let us analyze the local behavior of traveling wave profile reaching the critical points with $U=0$ of the system \eqref{systfast1}. These points are $(U,V)=(0,0)$ and $(U,V)=(0,-k\sqrt{n})$ and we are interested in the trajectories contained in the unstable manifold of the former and in the stable manifold of the latter. Moreover, the change of independent variable given in \eqref{eq.transf} can be equivalently expressed (for some $\eta_0\in\real$ fixed) as 
\begin{equation}\label{integr}
\xi(\eta)-\xi(\eta_0)=\frac{1}{\sqrt{n}}\int_{\eta_0}^{\eta}U(s)\,ds.
\end{equation}
For the critical point $(U,V)=(0,-k\sqrt{n})$, we have $V(\eta)\to-k\sqrt{n}$ as $\eta\to\infty$ and we deduce from the first equation of the system \eqref{systfast1} that 
$$
\dot{U}(\eta)\sim-\frac{k(1-n)}{\sqrt{n}}U(\eta), \quad \eta\to\infty,
$$ 
which gives a decreasing exponential behavior of $U(\eta)$ as $\eta\to\infty$. Coming back to \eqref{integr}, we infer that $\xi(\eta)\to\xi_0\in\real$ as $\eta\to\infty$, since 
$$
\int_{\eta_0}^{\infty}U(s)\,ds<\infty.
$$
Moreover, recalling the definition of $V$ in \eqref{changefast1}, we have 
$$
\lim\limits_{\xi\to\xi_0}\sqrt{n}f^{-n}(\xi)f'(\xi)=-k\sqrt{n},
$$
which readily leads to the interface behavior \eqref{rightinterf}. 

For the critical point $(U,V)=(0,0)$, since the system \eqref{systfast1} corresponds to the system \eqref{syst1} with exponents and coefficients given by \eqref{transf1}, we obtain from \eqref{cmf0} that the center-unstable manifold satisfies 
\begin{equation}\label{interm0}
V(\eta)\sim\frac{1}{k\sqrt{n}}U^{(q_1-1)/(n_1-1)}(\eta)=\frac{1}{k\sqrt{n}}U^{(q+1-2n)/(1-n)}(\eta), \quad \eta\to-\infty.
\end{equation}
We replace the equivalence \eqref{interm0} in the first equation of the system \eqref{systfast1} to find that 
$$
\dot{U}(\eta)\sim\frac{1-n}{kn\sqrt{n}}U^{(q+1-2n)/(1-n)+1}(\eta), \quad \eta\to-\infty,
$$
or, equivalently, after integration,
\begin{equation}\label{interm2}
U(\eta)\sim\left[\frac{q+1-2n}{kn\sqrt{n}}|\eta|\right]^{-(1-n)/(q+1-2n)}, \quad \eta\to-\infty.
\end{equation}
Since $q>n$, we have
$$
\frac{1-n}{q+1-2n}\in(0,1),
$$
and \eqref{interm2} together with \eqref{integr} imply that $\xi(\eta)\to-\infty$ as $\eta\to-\infty$. This gives the claimed positivity of $f$. Replacing $U$ and $V$ in \eqref{interm0} by their definitions in terms of $f$, we find 
$$
\sqrt{n}f^{-n}(\xi)f'(\xi)\sim\frac{1}{k\sqrt{n}}f^{q+1-2n}(\xi), \quad {\rm as} \ \xi\to-\infty,
$$
which is equivalent to
\begin{equation}\label{interm3}
f^{n-q-1}(\xi)f'(\xi)\sim\frac{1}{kn}, \quad {\rm as} \ \xi\to-\infty.
\end{equation}
An integration in \eqref{interm3} readily leads to the tail behavior \eqref{lefttail}, completing the proof.
\end{proof}

\medskip 

\noindent \textbf{Remark.} Note that the correspondence 
$$
(f(\xi),f'(\xi))\mapsto (g(\eta),g'(\eta))
$$
is a \emph{duality} (or involution), since applying it twice leads back to the original equation and profiles. Thus, we shall sometimes call $g$ the \emph{dual profile} of $f$ (or viceversa, $f$ the dual profile of $g$). Moreover, in terms of the phase plane variables, we have a direct mapping between the systems \eqref{syst1} and \eqref{systfast1} given by
$$
U=\frac{1}{\overline{X}}, \quad V=\sqrt{n}\frac{\overline{Y}}{\overline{X}}, \quad \frac{d\eta}{d\xi}=\overline{X}\sqrt{n},
$$
which is (up to the coefficient $\sqrt{n}$) the duality between the finite and infinite critical points (with $\overline{X}\to\infty$) of the system \eqref{syst1}, according to \cite[Theorem 2, Section 3.10]{Pe}. With respect to the initial system \eqref{oldsyst}, the correspondence is given by
$$
U=X^{1-n}, \quad V=\sqrt{n}X^{-n}Y, \quad \frac{d\eta}{d\xi}=\sqrt{n}X^{n-1}.
$$

\section{The strong absorption range $q\in(0,1)$}\label{sec.qsmall1}

This section is dedicated to the strong absorption range $q\in(0,1)$. In this case, no direct transformation to a system involving exponents $q>1$ similar to \eqref{transf1} seems to exist. The analysis is split according to the convection exponent $n$.

\subsection{Slow convection and strong absorption: $n>1$}\label{subsec.nbig1} 

Assume first $n>1$. We thus introduce from the beginning a new change of variable, by letting 
\begin{equation}\label{change4}
\widetilde{X}(\widetilde{\eta}):=f^{(1-q)/2}(\xi), \quad \widetilde{Y}(\widetilde{\eta}):=f^{-(1+q)/2}(\xi)f'(\xi),
\end{equation}
where $\widetilde{\eta}$ is a new independent variable defined implicitly by 
\begin{equation}\label{indvar2}
\frac{d\widetilde{\eta}}{d\xi}=f^{(q-1)/2}(\xi).
\end{equation}
Similar calculations as in the previous sections lead to the following system:
\begin{equation}\label{syst4}
\left\{\begin{array}{ll}\frac{d\widetilde{X}}{d\widetilde{\eta}}=\frac{1-q}{2}\widetilde{X}\widetilde{Y},\\[2mm]
\frac{d\widetilde{Y}}{d\widetilde{\eta}}=c\widetilde{X}\widetilde{Y}-\frac{q+1}{2}\widetilde{Y}^2-kn\widetilde{X}^{(2n-q-1)/(1-q)}\widetilde{Y}-\widetilde{X}^{2(p-q)/(1-q)}+1,\end{array}\right.
\end{equation}
noticing that 
$$
2(p-q)>1+q-2q=1-q, \quad 2n-1-q>1-q,
$$
since $p>1>q$ and $n>1$. We thus deduce that the vector field of the system \eqref{syst4} is of class $C^1$. The critical points of the system \eqref{syst4} are 
\begin{equation}\label{crit.points}
Q^{\pm}:=\left(0,\pm\sqrt{\frac{2}{1+q}}\right), \quad Q_1=(1,0).
\end{equation}
The local analysis of the two first critical points is given in the next result.
\begin{lemma}\label{lem.syst4}
The critical points $Q^{\pm}$ are saddle points. The stable manifold of $Q^+$ and the unstable manifold of $Q^{-}$ are both contained in the invariant line $\{\widetilde{X}=0\}$. The unstable manifold of $Q^+$ and the stable manifold of $Q^{-}$ are both one-dimensional and correspond to traveling wave profiles with an interface, more precisely
\begin{equation}\label{beh.interf}
\begin{split}
&f(\xi)\sim\left[\frac{1-q}{2}\sqrt{\frac{2}{q+1}}\right]^{2/(1-q)}\left(\xi-\xi_0\right)^{2/(1-q)}, \quad {\rm as} \ \ \xi\to\xi_0, \ \ \xi>\xi_0,\\[2mm]
&f(\xi)\sim\left[\frac{1-q}{2}\sqrt{\frac{2}{q+1}}\right]^{2/(1-q)}\left(\xi_0-\xi\right)^{2/(1-q)}, \quad {\rm as} \ \ \xi\to\xi_0, \ \ \xi<\xi_0,
\end{split}
\end{equation}
for arbitrary $\xi_0\in\real$. 
\end{lemma}
\begin{proof}
Letting for simplicity $\kappa:=\sqrt{2/(q+1)}$, we deduce by direct calculation that the linearization of the system \eqref{syst4} in a neighborhood of the critical points $Q^{\pm}$ has the matrix 
$$
M(Q^{\pm})=\begin{pmatrix}
	\pm\frac{(1-q)}{2}\kappa & 0 \\
	\pm c\kappa & \mp(q+1)\kappa
\end{pmatrix},
$$
and it is obvious that the eigenvalues of both $M(Q^+)$ and $M(Q^-)$ have opposite signs, hence both points are saddle points. Moreover, the negative eigenvalue of $M(Q^+)$ and the positive eigenvalue of $M(Q^-)$ have $(0,1)$ as eigenvector, and the invariance of the line $\{\widetilde{X}=0\}$ implies that the unstable manifold of $Q^-$ and the stable manifold of $Q^+$ are fully contained in this line. The unstable manifold of $Q^+$ and the stable manifold of $Q^-$ satisfy $\widetilde{Y}(\widetilde{\eta})\to\kappa$ as $\widetilde{\eta}\to-\infty$, respectively $\widetilde{Y}(\widetilde{\eta})\to-\kappa$ as $\widetilde{\eta}\to\infty$. 

We first derive from the definition of $\widetilde{\eta}$ that
\begin{equation}\label{int0}
\xi(\widetilde{\eta})=\int_0^{\widetilde{\eta}}f^{(1-q)/2}(s)\,ds=\int_0^{\widetilde{\eta}}\widetilde{X}(s)\,ds,
\end{equation}
while the first equation of the system \eqref{syst4} and the behavior of $\widetilde{Y}(\widetilde{\eta})$ as either $\widetilde{\eta}\to-\infty$ (in the case of $Q^+$) or $\widetilde{\eta}\to\infty$ (in the case of $Q^-$) give, respectively (for some $C>0$),
\begin{equation}\label{int1}
\begin{split}
&\widetilde{X}(\widetilde{\eta})\sim C\exp\left(\frac{(1-q)\kappa}{2}\widetilde{\eta}\right), \quad {\rm as} \ \widetilde{\eta}\to-\infty, \quad {\rm or}\\
&\widetilde{X}(\widetilde{\eta})\sim C\exp\left(-\frac{(1-q)\kappa}{2}\widetilde{\eta}\right), \quad {\rm as} \ \widetilde{\eta}\to\infty.
\end{split}
\end{equation}
In both cases, letting $\widetilde{\eta}\to\pm\infty$ in \eqref{int0} and taking into account the behavior in \eqref{int1}, we deduce that the improper integrals at $\pm\infty$ obtained from \eqref{int0} are convergent and thus $\widetilde{\eta}\to\pm\infty$ corresponds to a local behavior $\xi\to K$ for some $K\in\real$. Let us pick, for example, the critical point $Q^+$ and its unstable manifold. We have established already that it corresponds to a local behavior 
$$
\widetilde{Y}(\xi)\to\kappa, \quad {\rm as} \ \xi\to K, \ \xi>K,
$$
that is,
\begin{equation}\label{interm6}
\lim\limits_{\xi\to K^+}\left(f^{(1-q)/2}\right)'(\xi)=\frac{\kappa(1-q)}{2}.
\end{equation}
An application of L'H\^{o}pital's rule gives 
$$
\lim\limits_{\xi\to K^+}\frac{f^{(1-q)/2}(\xi)}{\xi-K}=\frac{\kappa(1-q)}{2},
$$
which is equivalent to the first behavior in \eqref{beh.interf} if we let $\xi_0=K$. The second behavior in \eqref{beh.interf} is obtained in a similar way.
\end{proof}
With the aid of Lemma \ref{lem.syst4}, we can prove the orbital equivalence of the systems \eqref{syst4} and \eqref{oldsyst} in the half-plane $\{X\geq0\}$ in an analogous way as we did in the previous sections. First of all, recalling the variables $(X,Y)$ of the system \eqref{oldsyst}, we infer from \eqref{change4} that 
\begin{equation}\label{equiv4}
\widetilde{X}=X^{(1-q)/2}, \quad \widetilde{Y}=X^{-(1+q)/2}Y,
\end{equation}
which can be inverted to deduce
\begin{equation}\label{equiv4.inv}
X=\widetilde{X}^{2/(1-q)}, \quad Y=\widetilde{X}^{(1+q)/(1-q)}\widetilde{Y}.
\end{equation}
The transformations \eqref{equiv4} and \eqref{equiv4.inv} ensure directly the orbital equivalence of the positive half-planes $\{X>0\}$ and $\{\widetilde{X}>0\}$. Let us consider next a trajectory connecting to one of critical points $Q^{\pm}$ in the system \eqref{syst4}. It is obvious by \eqref{equiv4.inv} that $(X,Y)\to(0,0)$ in the system \eqref{oldsyst}. 

Conversely, pick a trajectory connecting to $P_1=(0,0)$ in the system \eqref{oldsyst}, that is, with $(X,Y)\to(0,0)$. We infer from \eqref{equiv4} that $\widetilde{X}\to0$. Assume for contradiction that $\widetilde{Y}$ is unbounded along this trajectory. In this case, letting $X\in(0,X_0)$ sufficiently small (and thus $\widetilde{X}$ small as well), the second equation of the system \eqref{syst4} entails that there is $M>0$ sufficiently large such that the lines $\{\widetilde{Y}=\pm M\}$ have a unique direction of the flow (pointing downwards across the lines $\{|\widetilde{Y}|=M\}$) and thus $|\widetilde{Y}|\geq M$ on a terminal segment of this trajectory. Taking into account the definition of $\widetilde{Y}$, we obtain in this segment that 
\begin{equation}\label{estim}
|Y|=X^{(1+q)/2}|\widetilde{Y}|\geq MX^{(1+q)/2}.
\end{equation}
The inverse function theorem applied to the system \eqref{oldsyst} on this terminal segment gives
$$
\frac{dY}{dX}=c-knX^{n-1}+\frac{X^q-X^p}{Y},
$$
which, together with \eqref{estim}, implies that 
$$
\left|\frac{dY}{dX}\right|\leq|c|+knX_0^{n-1}+\frac{1}{M}X^{(q-1)/2}.
$$
An integration then gives that $Y=O(X^{(q+1)/2})$, which further implies that $\widetilde{Y}$ is bounded and a contradiction with the unboundedness assumption. This proof by contradiction ensures that $\widetilde{Y}$ remains bounded along any trajectory approaching $P_1=(0,0)$ in the $(X,Y)$-plane. Once again, assuming that $\widetilde{Y}$ has no limit as $(X,Y)\to(0,0)$, an argument of oscillation completely similar to the one employed in Section \ref{subsec.equiv} leads to a contradiction. We thus conclude that there is a traveling wave trajectory equivalence between the half-planes $\{\widetilde{X}\geq0\}$ of the system \eqref{syst4} and $\{X\geq0\}$ of the system \eqref{oldsyst}.

\subsection{Fast convection and strong absorption: $n\in(0,1)$}\label{subsec.fcsa}

Let us finally consider the range $q\in(0,1)$ and $n\in(0,1)$. This range is split into several cases depending on the relative position of $n$ with respect to $q$ and to $(q+1)/2$:

\medskip 

\noindent \textbf{Case 1: $1>q\geq n$.} We observe that in this case the change of variable \eqref{changefast1} leading to the system \eqref{systfast1} can be employed exactly as in Section \ref{sec.fastconv}, as the vector field of the system \eqref{systfast1} is of class $C^1$. The analysis is then exactly the same as in Section \ref{sec.fastconv}. Moreover, we note that the condition $n_1\leq(1+q_1)/2$ is no longer fulfilled, since it was equivalent to $q\geq1$, as it follows from \eqref{ineq.fast}.

\medskip 

\noindent \textbf{Interface behavior}. Since the analysis of this case is based on the system \eqref{systfast1}, Lemma \ref{lem.interfright} is still in force in this case and the outcome is exactly the same when $n<q$: a right interface given by \eqref{rightinterf} and an algebraic tail as $\xi\to-\infty$ given by \eqref{lefttail}. When $n=q$, the only change appears in the tail behavior. Indeed, a simple inspection of the equivalence \eqref{interm3} gives now 
$$
f(\xi)^{-1}f'(\xi)\sim\frac{1}{kn}, \quad {\rm as} \ \xi\to-\infty
$$
which is equivalent to an exponential behavior
\begin{equation}\label{exptail}
f(\xi)\sim C\exp\left(\frac{\xi}{kn}\right), \quad {\rm as} \ \xi\to-\infty, \quad C>0,
\end{equation}
instead of the one given by \eqref{lefttail}. A fully rigorous proof of \eqref{exptail} can be done by employing the equation of the center manifold in the system \eqref{systfast1}; indeed, straightforward calculations following the theory in \cite[Section 2.5]{Carr} lead to the equation  
$$
V=h(U)=\frac{U}{k\sqrt{n}}+O(U^2),
$$ 
which implies 
$$
\frac{f'(\xi)}{f(\xi)}=\frac{1}{kn}+O(f^{1-n}(\xi)), \quad {\rm as} \ \xi\to-\infty.
$$
Since 
$$
(f^{1-n})'(\xi)=(1-n)\frac{f'(\xi)}{f(\xi)}f^{1-n}(\xi)\sim\frac{1-n}{kn}f^{1-n}(\xi), \quad {\rm as} \ \xi\to-\infty,
$$
the improper integral 
$$
\int_{-\infty}^{\xi_0}f^{1-n}(\xi)\,d\xi
$$
is convergent and we deduce that 
$$
\lim\limits_{\xi\to-\infty}\left(\log f(\xi)-\frac{\xi}{kn}\right)<\infty,
$$ 
and the equivalence \eqref{exptail} follows. The right interface \eqref{rightinterf} remains valid also for $n=q<1$.

\medskip

\noindent \textbf{Case 2: $1>n>q$ and $n<(q+1)/2$}. In this case, we start from the system \eqref{systfast1}, which cannot be employed directly since 
$$
\frac{q+1-2n}{1-n}\in(0,1).
$$  
We proceed by setting 
$$
W(\eta):=U^{(q+1-2n)/(1-n)}(\eta),
$$
where $\eta$ is the independent variable introduced in \eqref{eq.transf}. By straightforward calculations, we obtain the system 
\begin{equation}\label{systfast2}
	\left\{\begin{array}{ll}
		\dot{W}=\frac{q+1-2n}{n}VW, \\[1mm]
		\dot{V}=-k\sqrt{n}V-V^2+\frac{c}{\sqrt{n}}W^{(1-n)/(q+1-2n)}V-W^{(p+1-2n)/(q+1-2n)}+W,\end{array}\right.
\end{equation}
whose vector field is of class $C^1$, since 
$$
\frac{p+1-2n}{q+1-2n}-1=\frac{p-q}{q+1-2n}>0,\quad \frac{1-n}{q+1-2n}-1=\frac{n-q}{q+1-2n}>0,
$$
owing to the inequalities $n>q$ and $q+1>2n$. Proceeding as in Section \ref{sec.fastconv}, we want to transform the system \eqref{systfast2} to the system \eqref{syst2} with parameters compatible to the range where \eqref{syst2} has been analyzed. To this end, we look for $(p_1,q_1,n_1)$ satisfying 
\begin{equation}\label{interm1}
\frac{q+1-2n}{n}=q_1-1, \quad \frac{1-n}{q+1-2n}=\frac{n_1-1}{q_1-1}, \quad \frac{p+1-2n}{q+1-2n}=\frac{p_1-1}{q_1-1}.
\end{equation}
Solving the system \eqref{interm1}, we find 
\begin{equation}\label{transf2}
q_1=\frac{q+1-n}{n}>1, \quad n_1=\frac{1}{n}>1, \quad p_1=\frac{p+1-n}{n}>q_1,
\end{equation}
noting that 
$$
n_1-q_1=\frac{1}{n}-\frac{q+1-n}{n}=\frac{n-q}{n}>0,
$$
hence $n_1>q_1>1$ and we are in the range of admissible exponents for which the system \eqref{syst2} has been employed. We find again that $c_1=-k\sqrt{n}$, $k_1=-c\sqrt{n}$, similarly as in \eqref{transf1}. We then proceed as in Section \ref{sec.fastconv} to conclude that the system \eqref{systfast2} is  equivalent at the level of trajectories to the system \eqref{syst2} (with the exponents given by \eqref{transf2}) which, at its turn, is equivalent to the system \eqref{oldsyst}. 

\medskip

\noindent \textbf{Interface behavior.} We can repeat the analysis in Lemma \ref{lem.interfright} in order to derive the right interface behavior \eqref{rightinterf} for the non-increasing traveling wave profiles. We also reach the equivalence \eqref{interm2} as in Lemma \ref{lem.interfright}, but notice that, in this range, 
$$
\frac{1-n}{q+1-2n}>1, 
$$
hence \eqref{integr} and \eqref{interm2} imply in this case that $\xi(\eta)\to\xi_0\in\real$ as $\eta\to-\infty$, which leads to a left interface. Moreover, we derive the precise interface behavior \eqref{leftint1} by an integration from \eqref{interm3}.

\medskip 

\noindent \textbf{Case 3: $1>n>q$ and $n>(q+1)/2$.} In this case, we start from the system \eqref{syst4}, which cannot be employed directly, since 
$$
\frac{2n-q-1}{1-q}\in(0,1).
$$
We thus introduce the new variable $\widetilde{Z}=\widetilde{X}^{(2n-q-1)/(1-q)}$ and we obtain after straightforward calculations that $(\widetilde{Z},\widetilde{Y})$ solve the system
\begin{equation}\label{systfast4}
	\left\{\begin{array}{ll}\frac{d\widetilde{Z}}{d\widetilde{\eta}}=\frac{2n-q-1}{2}\widetilde{Z}\widetilde{Y},\\[2mm]
		\frac{d\widetilde{Y}}{d\widetilde{\eta}}=c\widetilde{Z}^{(1-q)/(2n-q-1)}\widetilde{Y}-\frac{q+1}{2}\widetilde{Y}^2-kn\widetilde{Z}\widetilde{Y}-\widetilde{Z}^{2(p-q)/(2n-q-1)}+1,\end{array}\right.
\end{equation}
where the independent variable $\widetilde{\eta}$ is introduced in \eqref{indvar2}. Noticing that 
$$
\frac{1-q}{2n-q-1}-1=\frac{2(1-n)}{2n-q-1}>0, \quad \frac{2(p-q)}{2n-q-1}-1=\frac{2p+1-2n-q}{2n-q-1}>0,
$$
we conclude that the vector field of the system \eqref{systfast4} is $C^1$-regular. Its critical points are exactly the points $Q^{\pm}$ and $Q_1$ given in \eqref{crit.points} and the rest of the analysis follows closely the one performed in Section \ref{subsec.nbig1}. We omit the details, that can be completed along the ones in the above mentioned Section \ref{subsec.nbig1}.

\medskip 

\noindent \textbf{Interface behavior.} The interface behavior \eqref{beh.interf} still holds true on both sides (left and right) in this case, with a totally similar proof as the one of Lemma \ref{lem.syst4}.

\medskip 

\noindent \textbf{Case 4: $1>n>q$ and $n=(q+1)/2$.} In this case, we can use directly the system \eqref{syst4}, which becomes 
\begin{equation}\label{systfast3}
	\left\{\begin{array}{ll}\frac{d\widetilde{X}}{d\widetilde{\eta}}=\frac{1-q}{2}\widetilde{X}\widetilde{Y},\\[2mm]
		\frac{d\widetilde{Y}}{d\widetilde{\eta}}=c\widetilde{X}\widetilde{Y}-\frac{q+1}{2}\widetilde{Y}^2-\frac{k(q+1)}{2}\widetilde{Y}-\widetilde{X}^{2(p-q)/(1-q)}+1,\end{array}\right.
\end{equation}
Once again, proceeding by a direct analysis of the critical points of the system \eqref{systfast3} (two hyperbolic saddle points and the point $(1,0)$), one can easily show that the system \eqref{systfast3} is orbitally equivalent to the system \eqref{oldsyst}. However, in line with the previous cases, we continue by the alternative plan of employing a transformation, in this case mapping the system \eqref{systfast3} to the system \eqref{systq1}. To this end, we first let 
$$
\widetilde{Z}=\sqrt{\frac{q+1}{2}}\widetilde{Y}, \quad \widetilde{\eta_1}=\sqrt{\frac{q+1}{2}}\widetilde{\eta}
$$
and map the system \eqref{systfast3} into the system
\begin{equation}\label{systfast3bis}
	\left\{\begin{array}{ll}\frac{d\widetilde{X}}{d\widetilde{\eta_1}}=\frac{1-q}{1+q}\widetilde{X}\widetilde{Z},\\[2mm]
		\frac{d\widetilde{Z}}{d\widetilde{\eta_1}}=c\sqrt{\frac{2}{q+1}}\widetilde{X}\widetilde{Z}-\widetilde{Z}^2-k\sqrt{\frac{q+1}{2}}\widetilde{Z}-\widetilde{X}^{2(p-q)/(1-q)}+1,\end{array}\right.
\end{equation}
We thus look for exponents $(n_1,p_1,q_1)$ satisfying
$$
\frac{1-q}{1+q}=n_1-1, \quad \frac{2(p-q)}{1-q}=\frac{p_1-1}{n_1-1}, \quad q_1=1,
$$
whence 
\begin{equation}\label{transf4}
n_1=\frac{2}{q+1}>1, \quad p_1=\frac{2p-q+1}{1+q}, \quad q_1=1,
\end{equation}
noticing that 
$$
p_1-q_1=\frac{2(p-q)}{1+q}>0.
$$
By employing \eqref{transf4}, the system \eqref{systfast3bis} is mapped into the system \eqref{systq1} in the range of exponents for which \eqref{systq1} has been analyzed in Section \ref{subsec.q1}. By means of this transformation, we conclude that, also in this case, the system \eqref{syst4} is orbitally equivalent in the half-plane $\{\widetilde{X}>0\}$ to the system \eqref{oldsyst} in the half-plane $\{X>0\}$ and the correspondence of the waves reaches the boundaries of these half-planes in the same way as explained in Section \ref{subsec.equiv}. 

\medskip 

\noindent \textbf{Interface behavior.} Our starting point in this case is the system \eqref{syst4}, but let us note that, for $n=(q+1)/2$, its critical points with $\widetilde{X}=0$ are given by the solution to
$$
\frac{q+1}{2}\widetilde{Y}^2+\frac{k(q+1)}{2}\widetilde{Y}-1=0,
$$
that is, 
$$
Q^{\pm}=\left(0,L^{\pm}\right), \quad L^{\pm}:=\frac{-k\pm\sqrt{k^2+8/(q+1)}}{2}.
$$
The analysis is then identical to the one performed in Lemma \ref{lem.syst4}, implying that the traveling wave profiles in the unstable manifold of $Q^+$ and in the stable manifold of $Q^{-}$ present an interface behavior. The only difference relies on the fact that, in the calculation \eqref{interm6}, we have to replace the constant $\kappa$ by $L^+$ and $|L^-|$, hence the constants in front of the interface behavior \eqref{beh.interf} are replaced by 
$$
\left[\frac{1-q}{2}L^+\right]^{2/(1-q)} \quad {\rm and} \quad \left[\frac{1-q}{2}|L^-|\right]^{2/(1-q)},
$$ 
for $Q^+$, interface to the left, respectively for $Q^{-}$, interface to the right. We thus deduce the interface behaviors \eqref{rightint1} and \eqref{leftint2} in the case $n=(q+1)/2$.

\section{Proof of the main results}\label{sec.proof}

The transformations and analysis performed in the previous sections have shown that the various systems introduced in order to study the singular ranges $n\in(0,2)$ and $q\in(0,1)$, are equivalent at the level of traveling wave trajectories to the original system \eqref{oldsyst} employed in the proofs of the analogous results given in \cite{IS26a, IS26b} for $n\geq2$ and $q\geq1$. We are now ready to complete the proof of the main results.
\begin{proof}[Proof of Theorems \ref{th.TWs} and \ref{th.tailinterf}]
The analysis given in Section \ref{sec.notfast} shows that, for $n\in(1,2)$ and $q\geq1$, the systems employed therein are trajectory-equivalent in the half-plane $\{\overline{X}>0\}$ to the system \eqref{oldsyst} in the half-plane $\{X>0\}$. When $n>1$ and $q\in(0,1)$, a similar trajectory-equivalent half-plane is analyzed in Section \ref{subsec.nbig1}. Finally, in the fast convection range $n\in(0,1)$, the analysis is performed throughout several half-planes that are trajectory-equivalent to the half-plane $\{X>0\}$ of the system \eqref{oldsyst} as well. The conclusion is that one can work (in view of these orbital equivalences) with the system \eqref{oldsyst} in spite of its lack of $C^1$-regularity at the origin and repeat the analysis performed in \cite{IS26a} (recalling especially the monotonicity with respect to $c$, see \cite[Section 4]{IS26a}) to establish the claimed range of existence of traveling waves such that $f(\xi)\in[0,1]$ for any $\xi\in\real$. 

For the sake of completeness, we sketch below a monotonicity and continuity argument (with respect to $c$) leading to the fact that the existence ranges (with respect to the velocity $c$) are complete half-lines, as stated in Theorem \ref{th.TWs}. Letting $X\in(0,1)$ and noticing that the flow of the system \eqref{oldsyst} across the line segment $\{Y=0, X\in(0,1)\}$ points always upwards, one can observe that the two trajectories denoted by $l_c$ (starting from $P_1=(0,0)$), respectively $r_c$ (entering $P_1=(0,0)$) remain in their quadrant ($\{Y>0\}$ for $l_c$, $\{Y<0\}$ for $r_c$) for any $X\in(0,1)$. Thus, we can employ the inverse function theorem and define $W_c(X)=|Y(X)|=|f'|$, $X\in(0,1)$, with $W_c(0)=0$. It is straightforward to see that \eqref{TWODE} reads with this notation
\begin{equation}\label{TWODEbis}
W_c'(X)=\sigma(c-knX^{n-1})+\frac{X^q-X^p}{W_c(X)}, \quad \sigma=\begin{cases}
	1, & {\rm if} \ f'>0, \\ -1, & {\rm if} \ f'<0.
\end{cases}	
\end{equation}
Picking two different velocities $c_1$ and $c_2$, integrating \eqref{TWODEbis} on $(\epsilon,X)$ (with $X\in(0,1)$) and letting $\epsilon\to0$, we find (with $W_i:=W_{c_i}$, $i=1,2$)
\begin{equation}\label{integdif}
W_2(X)-W_1(X)+\int_0^{X}\frac{(t^q-t^p)(W_2-W_1)(t)}{W_1(t)W_2(t)}\,dt=\sigma(c_2-c_1)X, \quad X\in(0,1).
\end{equation}
On the one hand, this equation readily implies (by an argument of contradiction and taking into account that $X^q-X^p>0$ for $X\in(0,1)$) that
$$
{\rm sign}(W_2(X)-W_1(X))={\rm sign}(\sigma(c_2-c_1)),
$$
leading to the monotonicity with respect to $c$. On the other hand, since the sign of $W_2(X)-W_1(X)$ and of the integrand in \eqref{integdif} is the same one, we also deduce from \eqref{integdif} that 
$$
|W_2(X)-W_1(X)|\leq |c_2-c_1|X, \quad X\in[0,1],
$$
hence the continuity of the trajectories $l_c$ and $r_c$ with respect to $c$.

We are left to give an independent argument for the existence of traveling wave profiles in the case $c=0$, as an alternative to the (rather tedious) arguments analogous to \cite[Appendix]{IS26a}. Let $Z=W^2$ and $T=X^r$ for some $r>0$ to be chosen later. It follows from the chain rule and \eqref{TWODEbis} that 
\begin{equation}\label{TWODEbisbis}
\frac{dZ}{dT}=\frac{2}{r}\left[\sigma\left(cT^{(1-r)/r}-knT^{(n-r)/r}\right)\sqrt{Z_+}+\left(T^{q/r}-T^{p/r}\right)T^{(1-r)/r}\right],
\end{equation}
where $Z_+=\max\{Z,0\}$. Choosing $r=\min\{1,n\}$, we note that the right hand side of \eqref{TWODEbisbis} is continuous up to $T=0$ and an application of Peano's Theorem proves the existence of a solution to \eqref{TWODEbisbis} with $Z(0)=0$ for any value of $c$ (including $c=0$). Its uniqueness follows from the monotonicity argument above. Moreover, this unique solution can be extended at least up to $T=1$. Indeed, the right hand side of \eqref{TWODEbisbis} is continuous for $(T,Z)\in[0,1]\times\real$ and satisfies an estimate of the form
$$
|F(T,Z)|\le C(1+|Z|),\quad (T,Z)\in[0,1]\times\real,
$$
for some constant \(C>0\). Gronwall's Lemma therefore prevents finite time blow-up and the local solution provided by Peano's theorem can be continued (at least) up to \(T=1\). Moreover, if at some $T_0\in(0,1)$ we have $Z(T_0)\leq0$, then \eqref{TWODEbisbis} reads
$$
\frac{dZ}{dT}\big|_{T=T_0}=\frac{2}{r}\left[\left(T_0^{q/r}-T_0^{p/r}\right)T_0^{(1-r)/r}\right]>0,
$$
which shows that $Z(T)$ cannot become zero or negative at $T\in(0,1)$. Therefore $Z(T)>0$ for any $T\in(0,1)$ and, consequently, $W(T)$ is well defined up to $T=1$. The continuity with respect to $c$ and the fact that a direct connection is equivalent to $W_c(1)=0$ prove that the critical velocities $\overline{c}$, $\widetilde{c}$ are attained, as claimed.

The claimed positivity of the non-decreasing or non-increasing traveling waves in $\real$ for $n\in(1,2)$ and $q>1$ follows from the analysis in \cite{IS26a}, via the equivalence in Section \ref{sec.notfast}. When $n>1$ and $q\in(0,1)$, the outcome of Section \ref{subsec.nbig1} leads to the same conclusion regarding existence, while the interface behavior stems from Lemma \ref{lem.syst4}. In the fast convection range $n\in(0,1)$, the interface and tail behavior follow from Lemma \ref{lem.interfright} and its application in the various cases analyzed in Section \ref{subsec.fcsa}. Note that in the latter Section \ref{subsec.fcsa} we also give a precise characterization of the tail behavior as $\xi\to-\infty$ in the cases where positivity holds true. 
\end{proof}
We next turn our attention to the critical velocities $\overline{c}$ and $\widetilde{c}$. We start with the following auxiliary basic calculus result. 
\begin{lemma}\label{lem.aux}
Let $p>q>0$, $p>1$ and $X\in[0,1]$. Then the following inequality holds true:
\begin{equation}\label{ineq.aux}
X^q-X^p\leq(p-q)(1-X).
\end{equation}
\end{lemma}
\begin{proof}
We use the integral representation
$$
X^q-X^p=X^q(1-X^{p-q})=X^q\int_X^1(p-q)t^{p-q-1}\,dt.
$$
For $t\in[X,1]$, $X\in[0,1]$, we note that 
$$
X^qt^{p-q-1}\leq\max\{X^q,X^{p-1}\}\leq1,
$$
since both $q$ and $p-1$ are positive. It then follows that 
$$
X^q-X^p=(p-q)\int_X^1X^qt^{p-q-1}\,dt\leq(p-q)\int_X^1\,dt=(p-q)(1-X),
$$
completing the proof.
\end{proof}
\begin{proof}[Proof of Theorem \ref{th.critvel}]
Since the critical point $P_2=(1,0)$ in the system \eqref{oldsyst} is a stable node for $c\in(-\infty,kn-2\sqrt{p-q}]$, a stable focus for $c\in(kn-2\sqrt{p-q},kn)$, an unstable focus for $c\in(kn,kn+2\sqrt{p-q})$ and an unstable node for $c\geq kn+2\sqrt{p-q}$, the trajectory-equivalence of all the systems in the cases under study to \eqref{oldsyst} implies that 
$$
\overline{c}\leq kn-2\sqrt{p-q}, \quad \widetilde{c}\geq kn+2\sqrt{p-q},
$$
since in the focus range oscillations with respect to the $X$-axis are implicit and thus the definition of \emph{direct connection} in \eqref{crit.vel} is not fulfilled. Moreover, for $n\in(1,2)$, it follows from the analysis in \cite[Proposition 3.2 and Proposition 6.1]{IS26a} and the direct orbital equivalence to the system \eqref{oldsyst} established in Sections \ref{sec.notfast} and \ref{subsec.nbig1} that 
$$
\overline{c}\in[-2\sqrt{p-q},kn-2\sqrt{p-q}], \quad \widetilde{c}=kn+2\sqrt{p-q}.
$$
Let us now consider the fast convection range $n\in(0,1)$. We prove first that $\overline{c}=kn-2\sqrt{p-q}$ in this case. We work directly with the system \eqref{oldsyst} and consider the line of equation $Y=\sqrt{p-q}(1-X)$, with normal vector $\overline{n}=(\sqrt{p-q},1)$. Letting (to simplify the notation) $A=\sqrt{p-q}$, the direction of the flow of the system \eqref{oldsyst} across the line $Y=A(1-X)$ is given by the sign of the expression
\begin{equation*}
	\begin{split}
F(X)&=A(1-X)(c-knX^{n-1})+A^2(1-X)+X^q-X^p\\
&=A(1-X)\left[c-knX^{n-1}+A+\frac{X^q-X^p}{A(1-X)}\right].
	\end{split}
\end{equation*}
Taking into account that $n\in(0,1)$, we have $X^{n-1}\geq1$ for $X\in(0,1)$. We thus deduce from Lemma \ref{lem.aux} that 
$$
F(X)\leq A(1-X)(c-kn+2\sqrt{p-q})\leq0,
$$
provided $c\leq kn-2\sqrt{p-q}$. It then follows that the trajectory with any velocity $c\leq kn-2\sqrt{p-q}$ belonging on the unstable manifold of the critical point $P_1=(0,0)$ remains forever in the triangle limited by the coordinate axis and the line $Y=A(1-X)$. Since the coordinate $X$ is increasing along any such trajectory, a simple argument based on the Poincar\'e-Bendixson's Theorem (see for example \cite[Section 3.7]{Pe}) implies that the trajectory contained in the unstable manifold of the point $P_1$ in the system \eqref{oldsyst}  connects to $P_2$ for any $c\leq kn-2\sqrt{p-q}$. The definition \eqref{crit.vel} implies that $\overline{c}\geq kn-2\sqrt{p-q}$ and the equality follows, as claimed.

Let now $n\in(0,1)$ and $f$ be a non-increasing wave profile such that 
$$
\lim\limits_{\xi\to-\infty}f(\xi)=1, \quad \lim\limits_{\xi\to\infty}f(\xi)=0,
$$ 
and perform the typical order-reducing change of variable $Y(f)=f'<0$ in \eqref{TWODE}. We have $f''=Y'(f)Y(f)$ and \eqref{TWODE} becomes 
\begin{equation}\label{interm5}
Y'(f)=c-knf^{n-1}+\frac{f^q-f^p}{Y(f)}, \quad f\in(0,1).
\end{equation}
We integrate \eqref{interm5} with respect to $f$ on $[0,1]$ to obtain (taking into account that $Y(0)=Y(1)=0$) that 
\begin{equation}\label{decprof}
c-k-\int_0^1\frac{f^q-f^p}{-Y(f)}\,df=0,
\end{equation}
which implies $c>k$, since the integral term is positive. Thus, if $k\geq 2\sqrt{p-q}/(1-n)$, we deduce that any velocity of a non-increasing wave profile satisfies 
$$
c>k\geq kn+2\sqrt{p-q},
$$
and the strict inequality $\widetilde{c}>kn+2\sqrt{p-q}$ follows by taking infimum in the left hand side and recalling from Theorem \ref{th.TWs} that $\widetilde{c}$ is attained on a traveling wave profile.

We are left to prove the asymptotic behavior stated in \eqref{asympt.vel}. For a non-increasing wave profile, the inequality $\widetilde{c}>k$ follows from \eqref{decprof}, while for an non-decreasing wave profile (that is, $Y(f)=f'>0$) one obtains in a very similar way from \eqref{interm5} that 
\begin{equation}\label{incprof}
k-c=\int_0^1\frac{f^q-f^p}{Y(f)}\,df>0,
\end{equation}
whence $\overline{c}<k$. Fix next $\varepsilon>0$ and define
\[
S_{k,\varepsilon}(X)=k|X^n-X|+\varepsilon(1-X)>0, \quad X\in(0,1).
\]
Note that \(S_{k,\varepsilon}(0)=\varepsilon\) and \(S_{k,\varepsilon}(1)=0\). Moreover, let us show that, for any \(\varepsilon>0\) we have
\begin{equation}\label{M}
	M_{k,\varepsilon}:=\sup_{0<X<1}\frac{X^q-X^p}{S_{k,\varepsilon}(X)}
	\longrightarrow0 \quad {\rm as} \ k\to\infty.
\end{equation}
Indeed, on the one hand, for $X\in(0,\delta)$ sufficiently small we have
$$
\frac{X^q-X^p}{S_{k,\varepsilon}}\leq\frac{X^q-X^p}{\varepsilon(1-X)}\to0, \quad {\rm as} \ X\to0.
$$ 
On the other hand, for $X\geq\delta>0$ we have
$$
\frac{X^q-X^p}{S_{k,\varepsilon}}\leq\frac{X^q-X^p}{k|X^n-X|}\to0, \quad {\rm as} \ k\to\infty,
$$
since the right hand side of the previous inequality is bounded, observing that 
$$
\lim\limits_{X\to1}\frac{X^q-X^p}{|X^n-X|}=\frac{p-q}{|n-1|}.
$$
We have thus proved that \eqref{M} holds true. We split the rest of the analysis according to the value of $n$. 

\medskip

\noindent \textbf{Case 1: $n>1$.} In this case, considering the curve 
$$
Y=S_{k,\varepsilon}(X)=k(X-X^n)+\varepsilon(1-X), \quad X\in[0,1],
$$
with normal direction $\overline{n}=(-knX^{n-1}+k-\varepsilon,-1)$, the flow of the system \eqref{oldsyst} across this curve has the direction given by the sign of the expression
\begin{equation*}
	\begin{split}
H(X)&:=(-knX^{n-1}+k-\varepsilon)S_{k,\varepsilon}(X)-(c-knX^{n-1})S_{k,\varepsilon}(X)-X^q+X^p\\&=(k-\varepsilon-c)S_{k,\varepsilon}(X)-(X^q-X^p)=\left[k-\varepsilon-c-\frac{X^q-X^p}{S_{k,\varepsilon}}\right]S_{k,\varepsilon}.
\end{split}
\end{equation*}
Choosing $c=k-\varepsilon-M_{k,\varepsilon}$, we find that $H(X)\geq0$. Thus, the trajectory $l_c$ with this choice of $c$ remains forever in the compact region limited by the coordinate axis and the curve $Y=S_{k,\varepsilon}(X)$ and an application of the Poincar\'e-Bendixson's Theorem implies that $l_c$ is a direct connection from $P_1$ to $P_2$. In particular, 
$$
k>\overline{c}(k)\geq k-\varepsilon-M_{k,\varepsilon},
$$
which, together with \eqref{M} and the arbitrary choice of $\varepsilon$, leads to the asymptotic behavior stated in \eqref{asympt.vel}.

\medskip 

\noindent \textbf{Case 2: $n\in(0,1)$.} In this case we use for simplicity the change $Y\mapsto-Y$ and $\xi\mapsto-\xi$ in the system \eqref{oldsyst}, which allows to see the trajectory $r_c$ as the unstable trajectory $l_c$ corresponding to the origin $P_1=(0,0)$ in the transformed system 
\begin{equation}\label{oldsystbis}
	\left\{\begin{array}{ll}X'=Y, \\Y'=-cY+knX^{n-1}Y-X^p+X^q.\end{array}\right.
\end{equation}
We use again as barrier the curve 
$$
Y=S_{k,\varepsilon}(X)=k(X^n-X)+\varepsilon(1-X),
$$
with normal direction $\overline{n}=(knX^{n-1}-k-\varepsilon,-1)$. After a similar calculation as in Case 1, the direction of the flow of the system \eqref{oldsystbis} across the previous curve is given by the sign of the expression
$$
G(X):=\left[c-k-\varepsilon-\frac{X^q-X^p}{S_{k,\varepsilon}(X)}\right]S_{k,\varepsilon}(X).
$$
Once more, this is non-negative if choosing $c=k+\varepsilon+M_{k,\varepsilon}$. Completing the argument as in Case 1, we deduce that 
$$
k<\widetilde{c}(k)\leq k+\varepsilon+M_{k,\varepsilon},
$$
which, together with \eqref{M}, concludes the proof. 
\end{proof}

\noindent \textbf{Remarks. 1.} Note that, in the case $n\in(0,1)$, the velocity $c$ and the convection coefficient $k$ are interchanged by the transformation \eqref{eq.transf}-\eqref{transf1}; more precisely, if we also wish to get positive convection coefficients after the transformation \eqref{eq.transf}-\eqref{transf1}, we have to change the new independent variable $\eta$ into $-\eta$ (as indicated at the end of Section \ref{sec.fastconv}) and, with this change, an initially non-increasing wave profile $f(\xi)$ is mapped into an non-decreasing wave profile $g(-\eta)$. This fact explains the interplay of roles and explicit optimal values of the critical velocities $\overline{c}$ and $\widetilde{c}$ when passing from slow convection $n>1$ to fast convection $n\in(0,1)$.

\medskip 

\noindent \textbf{2.} Note also that the inequalities $\overline{c}<k$, $\widetilde{c}>k$ are strict, as stated in the table after Theorem \ref{th.critvel}, since the improper integrals in \eqref{decprof} and \eqref{incprof} are strictly positive and the optimal velocities are attained by traveling wave profiles.

\medskip 

\noindent \textbf{3.} As a consequence of Theorem \ref{th.critvel}, we have, for any $n\neq1$, 
$$
\widetilde{c}-\overline{c}=k|n-1|+2\sqrt{p-q}+o(1), \quad {\rm as} \ k\to\infty.
$$
In the limiting case $n=1$ (when the convection means simply a linear transport term) it follows from \cite{IS26a} that $\overline{c}=k-2\sqrt{p-q}$, $\widetilde{c}=k+2\sqrt{p-q}$ and then $\widetilde{c}-\overline{c}=4\sqrt{p-q}$, which does not depend on $k$. We thus observe that the distance between the critical velocities increases linearly with $k$ for $n\neq1$ and remains constant for $n=1$.

\medskip

We are finally left with the proof of the last  theorem, which is immediate. 
\begin{proof}[Proof of Theorem \ref{th.transition}]
The existence of $k^*(n,p,q)$ follows as in \cite[Theorem 3.4]{IS26b}. In particular, when $n\in(1,2)$ and $n\leq(1+q)/2$, the equivalence at the level of the trajectories between the various $(\overline{X},\overline{Y})$-planes and the $(X,Y)$-plane ensures that we can apply also in our case the second part of \cite[Theorem 3.4]{IS26b}, ensuring that $k^*(n,p,q)=2\sqrt{p-q}/n$. For $n\in(0,1)$, the same optimal value of $k^*(n,p,q)$ follows from the already proven fact that $\overline{c}=kn-2\sqrt{p-q}$, as claimed.
\end{proof}
	
	\bigskip
	
	\noindent \textbf{Acknowledgements} This work is partially supported by the Spanish project PID2024-160967NB-I00.
	
	\bigskip
	
	\noindent \textbf{Data availability} Our manuscript has no associated data.
	
	\bigskip
	
	\noindent \textbf{Conflict of interest} The authors declare that there is no conflict of interest.
	
	\bigskip 
	
	\noindent \textbf{Declaration of generative AI assistance.} The authors acknowledge the use of ChatGPT (OpenAI) during the preparation of this manuscript for mathematical discussions, the verification of computations, the exploration of alternative approaches to some of the proofs, and the improvement of the presentation. All mathematical arguments and results have been independently reviewed and carefully verified by the authors, who take full responsibility for the content of this paper.

	\bibliographystyle{plain}

	\end{document}